\documentclass[11pt]{amsart}

\usepackage[T1]{fontenc}
\usepackage{lmodern}
\usepackage{mathtools,amssymb,amsthm}
\usepackage{microtype}
\usepackage{xcolor}
\usepackage{thmtools}
\usepackage[numbers,sort&compress]{natbib}
\usepackage[hidelinks,pdfusetitle]{hyperref}
\usepackage[nameinlink,noabbrev]{cleveref}

\providecommand*{\doi}[1]{\href{https://doi.org/#1}{\nolinkurl{doi:#1}}}

\newcommand{\sizeof}[1]{{\lvert #1 \rvert}}

\newcommand{\acl}[1]{{\textnormal{acl}(#1)}}

\newcommand{\res}{\mathchoice{\!\upharpoonright}{\!\upharpoonright}{\!\upharpoonright}{\!\upharpoonright}}

\newcommand{\monster}[1]{{\mathfrak{C}_{#1}}}

\newcommand{\tp}[3]{{\textnormal{tp}^{#3}(#1/#2)}}

\newcommand{\N}{{\mathbb{N}}}

\newcommand{\Z}{{\mathbb{Z}}}
\newcommand{\Q}{\mathbb{Q}}
\newcommand{\R}{\mathbb{R}}

\newcommand{\indstruc}[2]{{\textnormal{Ind}_{#2}(#1)}}
\newcommand{\fulllang}{L}
\newcommand{\fulltheory}{T}
\newcommand{\fullstruc}{\mathcal \fulldomain}
\newcommand{\fulldomain}{N}
\newcommand{\fullmonster}{{\monster{\fulltheory}}}
\newcommand{\smalllang}{{L_0}}
\newcommand{\smalldomain}{{N_0}}
\newcommand{\smallstruc}{{\mathcal{N}_0}}
\newcommand{\smalltheory}{{T_0}}

\newcommand{\pairsuperlang}{{\fulllang_1}}
\newcommand{\pairsupertheory}{{\fulltheory_1}}

\newcommand{\presstruc}{{\Z_\textnormal{Pr}}}

\newcommand{\rcfstruc}{{\R_\textnormal{RCF}}}

\newcommand{\natpresstruc}{{\N_\textnormal{Pr}}}

\newcommand{\natstruc}{{\mathcal N}}
\newcommand{\theory}[1]{{\textnormal{Th}(#1)}}
\newcommand{\natnamedset}{R}
\newcommand{\natnamedsetstruc}{{\mathcal \natnamedset}}
\newcommand{\lang}[1]{{\textnormal{Lang}(#1)}}
\newcommand{\realstruc}{{\mathcal R}}
\newcommand{\realnamedset}{G}
\newcommand{\realnamedsetstruc}{{\mathcal \realnamedset}}
\newcommand{\domain}{M}
\newcommand{\struc}{{\mathcal \domain}}
\newcommand{\namedset}{Q}
\newcommand{\namedsetstruc}{{\mathcal \namedset}}
\newcommand{\suc}[1]{{{\mathbf S}^{#1}}}

\newcommand{\namedsetlang}{{L_\namedsetstruc}}
\newcommand{\namedsettheory}{{T_\namedsetstruc}}
\newcommand{\resol}[1]{{(\textnormal{Res})_{#1}}}
\newcommand{\resnip}{\resol{\textnormal{NIP}}}
\newcommand{\resdist}{\resol{\textnormal{dist}}}

\newcommand{\isreductof}{\subseteq_\textnormal{def}}
\newcommand{\expands}{\supseteq_\textnormal{def}}
\newcommand{\pse}[1]{{(\textnormal{PSE})_{#1}}}
\input{theorems.tex}

\newcommand*{\preprinttitle}{NIP and distality of enriched structures, and tame expansions of \((\N,<)\) and the real field}
\newcommand*{\preprintkeywords}{Distality, NIP, stable embeddedness}
\title[NIP and distality of enriched structures]{\preprinttitle}
\author{Jakob Schreiber}
\address{TU Wien, Vienna, Austria}
\email{jakob.schreiber@tuwien.ac.at}
\thanks{Funded by the European Union (ERC, POCOCOP, 101071674). Views and opinions expressed are however those of the author(s) only and do not necessarily reflect those of the European Union or the European Research Council Executive Agency. Neither the European Union nor the granting authority can be held responsible for them.}
\thanks{\emph{Further acknowledgements.} The main ideas and proofs were developed in the context of the author's master's thesis at the University of Oxford under the supervision of Michael Benedikt, and generalizations of these results were pursued after discussion with Martin Bays. The author further thanks Martin Bays for feedback on terminology for this paper.}
\thanks{\emph{Use of AI.} The author developed the main ideas presented in this paper without the use of AI and made very limited use of AI in working out the proofs. In the subsequent work, ChatGPT (OpenAI) was used for literature research, to check proofs for correctness and to obtain feedback on structure, wording and notation in the writing process. Moreover, several generalizations and simplifications presented in this paper were obtained in discussion with ChatGPT}
\keywords{\preprintkeywords}
\hypersetup{pdftitle={\preprinttitle},pdfkeywords={\preprintkeywords}}
\date{}

\begin{document}

\begin{abstract}
We develop abstract criteria for NIP and distality of theories with a distinguished definable set. Notably, we get that enriching a stably embedded definable set in a distal theory by a distal expansion of its induced structure preserves distality. Using our criteria, we prove that, over any distal expansion of \((\mathbb N,<)\), enriching an arbitrary subset by an expansion of its induced structure yields an NIP, respectively distal, structure if and only if the structure placed on the subset is NIP, respectively distal. As a consequence, we establish the equivalence of the questions of Walsberg and Tong concerning the existence of NIP, non-distal expansions of \((\mathbb N,<)\) and unary predicate expansions of Presburger arithmetic. Using the same abstract criteria, we also obtain a distality transfer theorem for discrete cyclic multiplicative subgroups of o-minimal expansions of the real field with field of exponents \(\mathbb Q\). Finally, we give a characterization of the sets of natural numbers with minimal Presburger-induced structure.
\end{abstract}

\maketitle

\section{Introduction}\label{sec:intro}

Distality is a generalization of o-minimality and an established notion of model-theoretic tameness alongside NIP and stability. Its introduction by Simon in 2013 \cite{Simon2013Distal} was an attempt to characterize the class of purely unstable NIP theories. This class contains, for example, o-minimal theories like DLO and RCF, and other ordered NIP theories like Presburger arithmetic. While the previous examples have all been proved distal, and all distal theories are indeed NIP and unstable, there are NIP theories that are neither distal nor stable. Moreover, there even exist NIP, non-distal theories with a definable total order \cite{Simon2015GuideNIP}. However, it is hard to think of such examples when the order in question has order type \(\omega\).

In \cite[Question~11.16]{walsberg2022}, Walsberg asked the following question: Is there an expansion of \((\N,<)\) whose theory is NIP but not distal? In 2025, Tong \cite[Question~1.2]{tong2025distal} asked a similar question: Is there \(R \subseteq \N\) such that \(\theory{\Z,+,<,R}\) is NIP and non-distal? To the author's knowledge, both questions are still open, and we do not answer either in the present paper. We do, however, prove their equivalence and develop general tools for analyzing the tameness of expansions of arbitrary structures. In particular, of structures expanding the standard order \((\N,<)\). Our main result shows that, over any distal expansion of \((\N,<)\), NIP and distality of an enrichment are determined entirely by the structure placed on the distinguished subset together with the structure induced on it by the base. To state this more precisely, we first introduce a few bits of notation.

\subsection{Enrichments of structures}

Let \(\struc\) be a structure with domain \(\domain\), and \(\namedsetstruc\) a structure in a disjoint signature and domain \(\namedset \subseteq \domain\). We denote as \(\struc[\namedsetstruc]\) the \emph{enrichment} of \(\struc\) by \(\namedsetstruc\), i.e.\ the expansion of \(\struc\) obtained by adding a unary predicate interpreted as \(\namedset\) and further adding all the relations of \(\namedsetstruc\), named by symbols of the corresponding arity, and we write \(\indstruc{\namedset}{\struc}\) for the structure with universe \(\namedset\) that has as relations the restrictions to \(\namedset\) of all \(\emptyset\)-definable relations of \(\struc\). We call \(\indstruc{\namedset}{\struc}\) the \emph{structure induced by \(\struc\) on \(\namedset\)}. Note that we do not require \(\namedset\) to be definable in \(\struc\).

\begin{definition}\label{def:strong-determination}
    By saying that \(\namedsetstruc\) \emph{determines NIP} over \(\struc\) we mean that \(\struc[\namedsetstruc]\) is NIP if and only if \(\namedsetstruc\) is NIP. The notion of \(\namedsetstruc\) \emph{determining distality} over \(\struc\) is analogous.

    We say that \(\namedsetstruc\) \emph{strongly determines NIP} over \(\struc\) if, for all \(\namedsetstruc' \expands \namedsetstruc\), \(\struc[\namedsetstruc']\) is NIP if and only if \(\namedsetstruc'\) is NIP. The notion of \(\namedsetstruc\) \emph{strongly determining distality} over \(\struc\) is analogous.

    We say that the set \(\namedset\) \emph{(strongly) determines NIP} over \(\struc\) if \(\indstruc{\namedset}{\struc}\) does, and analogously for distality.
\end{definition}

If \(\namedset\) is \(\emptyset\)-definable in \(\struc\), we say that it is \emph{stably embedded} in \(\theory{\struc}\) if, in every elementary extension of \(\struc\), every restriction to \(\namedset\) of a relation definable with parameters is definable with parameters from \(\namedset\).

\subsection{Expansions of \((\N,<)\)}

The main result of this paper is the following:

\begin{introtheorem}\label{introthm:nat-anchor}
    Let \(\natstruc\) be a distal expansion of \((\N,<)\) and let \(\natnamedset \subseteq \N\) be arbitrary. Then \(\natnamedset\) is stably embedded in \(\theory{\natstruc,\natnamedset}\), and \(\natnamedset\) strongly determines NIP and distality over \(\natstruc\).
\end{introtheorem}

The quantifiers in this result give it applications in proving the existence of distal expansions (see \autoref{subsec:nat-anchor}) as well as in proving distality of concrete expansions. In particular, it lets us prove that Walsberg's question is equivalent to Tong's:

\begin{introtheorem}\label{introthm:question-equivalences}
    Let \(\natstruc\) be any distal expansion of \((\N,<)\), let \(\struc\) be any distal expansion of \((\N,+,<)\), and let \(\mathcal Z\) be any distal expansion of \((\Z,+,<)\), all with countable signature. Then the following are equivalent:
    \begin{itemize}
        \item All NIP expansions of \((\N,<)\) are distal.
        \item All NIP expansions of \(\natstruc\) are distal.
        \item For all \(\natnamedset \subseteq \N\), if \((\struc;\natnamedset)\) is NIP, then it is distal.
        \item For all \(\natnamedset \subseteq \N\), if \((\mathcal{Z};\natnamedset)\) is NIP, then it is distal.
    \end{itemize}
\end{introtheorem}

Consequently, to solve Walsberg's question, it suffices to look at expansions of the standard model \(\natpresstruc = (\N,+,<)\), equivalently \(\presstruc = (\Z,+,<)\) (see \autoref{lem:bi-interpetability}), of Presburger arithmetic by some \(\natnamedset \subseteq \N\). The question is: for which such \(\natnamedset\) is \((\natpresstruc,\natnamedset)\) NIP and/or distal?

There is a lot of previous work on this question. Indeed, Lambotte-Point \cite{LambottePoint2020} show that, if \(\natnamedset\) is congruence-periodic and regular -- the latter is also called ``sparse'' (see \cite[Theorem~2.27]{tong2025distal}) -- then \((\presstruc,\natnamedset)\) is NIP. Tong \cite{tong2025distal} showed that this expansion is even distal, and did so by an effective construction. Lambotte \cite[Corollary~5.6.8]{Lambotte2021TamePairs} showed that regularity alone suffices for NIP. Using methods from model theory, Okura \cite[Theorem~3.24]{Okura2026DistalExpansions} shows that it suffices for distality if \(R\) is almost-sparse, which is a weaker form of regularity.

\autoref{introthm:nat-anchor} provides an alternative method for proving distality of such expansions. Indeed, it says that, for any \(\natnamedset \subseteq \N\), \((\natpresstruc,\natnamedset)\) is distal exactly when \(\indstruc{\natnamedset}{\natpresstruc}\) is. To show distality of \((\N,+,<,R)\) it therefore suffices to show that \(\indstruc{R}{\natpresstruc}\) is interdefinable with a distal structure on \(R\). Especially because of \autoref{introthm:question-equivalences}, this motivates the study of relationships between arithmetic properties of subsets of \(\N\) and their induced structure in the standard model of Presburger arithmetic. To demonstrate this, we give an exact characterization of the sets with minimal Presburger-induced structure:

\begin{introtheorem}\label{introthm:min-presburger-indstruc}
    Suppose \(R = \{r_0<r_1<...\} \subseteq \N\). Then we have the following equivalences.
    \begin{itemize}
        \item \(\indstruc{R}{\natpresstruc}\) is interdefinable with \((R,<)\) if and only if \(\frac{r_{n+1}}{r_n}\to \lambda\), where either \(\lambda=\infty\) or \(\lambda\) is transcendental, and, for all \(m \geq 1\), \(r_n \mod m\) is eventually constant.
        \item \(\indstruc{S}{\natpresstruc}\) is interdefinable with \((S,<)\) for every \(S \subseteq R\) if and only if \(\frac{r_{n+1}}{r_n}\to \infty\), and, for all \(m \geq 1\), \(r_n \mod m\) is eventually constant.
    \end{itemize}
\end{introtheorem}

Conant et al.\ \cite[Definition~7.4, Lemma~7.7(a) and Corollary~7.25]{ConantDElbeeHaleviJimenezRideauKikuchi2025Enriching} call the sets in the second item ``vaporous''. Interestingly, they prove that the structure induced by \((\Z,+,1)\) on a vaporous set is minimal, i.e.\ interdefinable (with parameters) with pure equality. However, they show that being vaporous is not necessary in this case.

As another remark we want to add that the existence of a set with minimal induced structure is not a coincidence. Indeed, we show in \autoref{prop:thinning-lemma} that, for any \(\natstruc \expands (\N,<)\) in a countable language, we can find, for any infinite \(D \subseteq \N\), an infinite \(\natnamedset \subseteq D\) such that, for all \(S \subseteq \natnamedset\), we have that \(\indstruc{S}{\natstruc}\) is minimal modulo interdefinability, i.e.\ interdefinable with \((S,<)\) -- in particular, \((\natstruc,S)\) is distal when \(\natstruc\) is.

\subsection{Expansions of the real field}

The same method that lets us prove \autoref{introthm:nat-anchor} -- we explain it below -- also lets us prove a result about distal expansions of the real field. Using results by Tychonievich \cite{Tychonievich2013Tameness}, we generalize a result by Hieronymi and Nell \cite{hieronymi2017distal}.

\begin{introtheorem}\label{introthm:real-enrichment}
    Let \(\realstruc\) be an o-minimal expansion of the ordered real field, \(\gamma>1\), \(\realnamedset\coloneqq\gamma^\Z\), and \(\realnamedsetstruc \coloneqq (\realnamedset,*,<)\). Then the following are equivalent:
    \begin{itemize}
        \item \(\realstruc\) has field of exponents \(\Q\).
        \item \(\realnamedsetstruc\) strongly determines NIP and distality over \(\realstruc\).
    \end{itemize}
\end{introtheorem}

Note that \(\realnamedsetstruc\) is isomorphic to the standard model \((\Z,+,<)\) of Presburger arithmetic over the integers, and suppose \(\realstruc\) has field of exponents \(\Q\). Since Presburger arithmetic is distal, we get, in particular, distality of \((\realstruc,\gamma^\Z)\), thereby recovering the result in \cite{hieronymi2017distal}. We further obtain that, for any expansion \(\mathcal{Z}\) of \(\presstruc\), placed on \(\gamma^\Z\) via the isomorphism \(z \mapsto \gamma^z\) -- we denote the image of \(\mathcal{Z}\) under this isomorphism as \(\gamma^\mathcal{Z}\) -- we have that \(\realstruc[\gamma^\mathcal{Z}]\) is NIP if and only if \(\mathcal{Z}\) is, and analogously for distality.

\subsection{General criteria for NIP and distality}

In order to prove \autoref{introthm:nat-anchor} and \autoref{introthm:real-enrichment}, we develop tools for proving that a structure \(\namedsetstruc\) (strongly) determines NIP or distality over another structure \(\struc\). We do this by first abstracting further and considering an arbitrary theory \(\fulltheory\) with an \(\emptyset\)-definable set \(\namedset\), and giving criteria for two things:
\begin{itemize}
    \item[(1)] NIP and distality of \(\fulltheory\);
    \item[(2)] NIP and distality of an enrichment \(\fulltheory[\namedsetstruc]\) (see beginning of \autoref{sec:enrichment}) of \(\fulltheory\) by extra structure \(\namedsetstruc\) on \(\namedset\).
\end{itemize}
An independent result we get from the latter is the distal analogue of the corresponding enrichment results proven for NIP, stability, \(\textnormal{NTP}_2\), and other tameness notions \cite{ChernikovSimon2015ExternallyDefinableII,JahnkeSimon2019NIPHenselian,ConantDElbeeHaleviJimenezRideauKikuchi2025Enriching}:

\begin{introtheorem}\label{introthm:enrichment}
    Let \(\fulltheory\) be a complete distal theory and let \(\namedset\) be an \(\emptyset\)-definable stably embedded set in \(\fulltheory\). Fix an arbitrary structure \(\namedsetstruc\) expanding \(\indstruc{\namedset}{\fulltheory}\) (see beginning of \autoref{sec:preliminaries}), and let \(\fulltheory[\namedsetstruc]\) be the corresponding enrichment of \(\fulltheory\). Then \(\fulltheory[\namedsetstruc]\) is distal if and only if \(\theory{\namedsetstruc}\) is distal.
\end{introtheorem}

For the NIP part of (1), we generalize notions and methods due to Jahnke and Simon \cite{JahnkeSimon2019NIPHenselian}, to get a criterion similar to one due to Soto Moreno \cite{SotoMoreno2026Fragments}. Indeed, we say that a tuple \(\bar b\) is resolved over a model \(\struc\) if \(\acl{\bar b\domain} \cap \namedset = \domain \cap \namedset\), we say that a type \(\tp{\bar b}{\domain}{}\) is resolved if \(\bar b\) is resolved over \(\struc\), and we present a condition \(\resnip\) (see \autoref{def:resolution-conditions}) on resolved types (cf.\ \cite{JahnkeSimon2019NIPHenselian,SotoMoreno2026Fragments}). We then prove that \(\fulltheory\) is NIP if and only if \(\namedset\) is dependent (see \autoref{def:dependent}) in \(\fulltheory\) and the condition \(\resnip\) holds.

For the distality part of (1), we introduce, using terminology from \cite{ChernikovMennen2025SemiEquational}, an analogous condition, \(\resdist\) (see \autoref{def:resolution-conditions}), on the same kind of types and prove the analogous statement: \(\fulltheory\) is distal if and only if \(\namedset\) is co-distal (see \autoref{def:distal}) in \(\fulltheory\) and the condition \(\resdist\) holds. The proof is similar to the one of the NIP criterion and notably uses results due to Aschenbrenner et al.\ \cite{AschenbrennerChernikovGehretZiegler2022Distality}, as well as Chernikov and Mennen \cite{ChernikovMennen2025SemiEquational}.

For (2), we assume that \(\namedset\) is stably embedded in \(\fulltheory\) and that \(\namedsetstruc \expands \indstruc{\namedset}{\fulltheory}\). We combine these methods with results due to Conant et al.\ \cite{ConantDElbeeHaleviJimenezRideauKikuchi2025Enriching}, and prove: if the condition \(\resnip\) holds, then \(\fulltheory[\namedsetstruc]\) is NIP if and only if \(\theory{\namedsetstruc}\) is NIP; and, if the condition \(\resdist\) holds, then \(\fulltheory[\namedsetstruc]\) is distal if and only if \(\theory{\namedsetstruc}\) is distal. \autoref{introthm:enrichment} is a corollary of this result.

Towards proving \autoref{introthm:nat-anchor} and \autoref{introthm:real-enrichment}, we then specialize to the case where \(\fulltheory\) is of the form \(\theory{\struc[\namedsetstruc]}\). We prove in \autoref{cor:distality-anchors} that, if \(\namedsetstruc\) is purely stably embedded in \(\fulltheory\) (see \autoref{def:pse}), then \(\resnip\) implies that \(\namedsetstruc\) strongly determines NIP over \(\struc\), and \(\resdist\) implies that \(\namedsetstruc\) strongly determines distality over \(\struc\). The equivalent formulation of pure stable embeddedness in terms of types in \autoref{lem:pse} is similar to condition~(2) in \cite[Theorem~2.10]{Okura2026DistalExpansions}. To verify pure stable embeddedness and \(\resol{\theory{\struc}}\) in both applications, we give in \autoref{subsec:proving-pse-and-res} a sufficient condition in terms of homogeneous sets. The proof is by a back-and-forth argument inspired by the one in \cite{Okura2026DistalExpansions}.

\subsection{Structure of the paper}

After the preliminaries in \autoref{sec:preliminaries}, we develop, in \autoref{sec:abstract-criteria}, general criteria for NIP and distality, then, in \autoref{sec:specialized-tameness}, we apply these criteria to theories of specified structures, and, in \autoref{sec:enrichment}, we present the results about theory-level enrichments. In \autoref{sec:applications} we apply these tools to expansions of the natural numbers and the real field. In \autoref{sec:presburger-extensions} we establish the Presburger characterizations and the equivalence of the Tong–Walsberg questions. The appendix contains two technical proofs about indiscernible sequences.

\section{Preliminaries}\label{sec:preliminaries}

In this section we list a few conventions, definitions, and facts we reference later upon use.

\subsection{Preliminaries from model theory}

We write tuples with an overbar, e.g.\ \(\bar a\), and we write \(\sizeof{\bar a}\) for the length of \(\bar a\). Tuples can always be infinite unless specified otherwise. For a function \(f\), we write \(f \bar a\) for pointwise application, i.e.\ for the tuple \(f(\bar a_1)...f(\bar a_k)\), where \(f\) is of arity \(\sizeof{\bar a_1}=...=\sizeof{\bar a_k}\) and \(\bar a = \bar a_1...\bar a_k\).

We write structures \(\struc\) in calligraphic letters and their domains \(\domain\) in normal letters. We denote as \(\lang{\struc}\) the signature of \(\struc\). If \(\namedset \subseteq \domain^k\), we define \(\indstruc{\namedset}{\struc}\) as the structure having domain \(\namedset\) and as relations the restrictions to \(\namedset\) of all relations on \(\domain^k\) that are \(\emptyset\)-definable in \(\struc\). For a \(\lang{\struc}\)-formula \(\varphi(\bar x)\), possibly with parameters from \(\domain\), we write \(\varphi(\struc)\) for the set \(\{\bar m \in \domain^\sizeof{\bar x} \mid \struc \models \varphi(\bar m)\}\). For \(B \subseteq \domain\) and \(\bar a\) a tuple from \(\domain\), we denote as \(\tp{\bar a}{B}{\struc}\) the type of \(\bar a\) over \(B\) in \(\struc\), and as \(\bar a\equiv_B^{\struc}\bar a'\) the equality of the respective types.

For structures \(\mathcal A,\mathcal B\) on the same universe, we write \(\mathcal A \isreductof \mathcal B\), or \(\mathcal B \expands \mathcal A\), and say that \(\mathcal A\) is a reduct of \(\mathcal B\), or that \(\mathcal B\) expands \(\mathcal A\), if every parameter-free definable relation of \(\mathcal A\) is parameter-free definable in \(\mathcal B\). We call the structures interdefinable if \(\mathcal A \isreductof \mathcal B\) and \(\mathcal B \isreductof \mathcal A\). We call them interdefinable with parameters if they define the same relations with parameters.

For a language \(\fulllang\) and a complete \(\fulllang\)-theory \(\fulltheory\) that has an infinite model, we denote as \(\fullmonster\) a sufficiently saturated and strongly homogeneous \emph{monster model} of \(\fulltheory\). See e.g.\ \cite{marker:model-theory} for this convention. For the domain of \(\fullmonster\), we just write \(\fullmonster\), as an exception to our usual convention. We call objects \emph{small} when they are hereditarily of smaller size than the saturation cardinal of the monster. Unless stated otherwise, we always assume that tuples, parameter sets and index sets are small.

We say that a relation \(\namedset\) of arity \(\sizeof{\bar x}\) is \(\emptyset\)-definable in \(\fulltheory\) if there is a parameter-free \(\fulllang\)-formula \(\varphi(\bar x)\) with \(\varphi(\fullmonster)=\namedset\). For a small model \(\struc \preccurlyeq \fullmonster\), we write \(\namedset(\struc) \coloneqq \namedset \cap \domain^\sizeof{\bar x}\). We denote as \(\tp{\bar b}{A}{\fulltheory}\) the complete type of \(\bar b\) over \(A\) in \(\fullmonster\), and \(\bar b\equiv_A^{\fulltheory}\bar b'\) for equality of the respective types.

We write \(\indstruc{\namedset}{\fulltheory}\) for the induced structure in \(\fullmonster\), i.e.\ \(\indstruc{\namedset}{\fulltheory} = \indstruc{\namedset}{\fullmonster}\). We call \(\namedset\) \emph{stably embedded} in \(\fulltheory\) if every definable subset of every finite power of \(\namedset\) is definable, in \(\fullmonster\), with parameters from \(\namedset\).

When we say that we \emph{work in a model}, we mean that all tuples and sets come from its domain unless specified otherwise, and that all truth of formulae, types, etc.\ are taken in that model.

\smallskip

For the remainder of this section, let \(\fulltheory\) be a complete \(\fulllang\)-theory with an infinite model. We work in \(\fullmonster\).

\subsection{Indiscernibles and dependence}

The \emph{EM-type} of a sequence \(I\) over \(A\) consists of the formulae over \(A\) which hold of every increasing tuple from \(I\) of the appropriate length. A sequence \(J\) realizes this EM-type if every formula in it holds of every increasing tuple of the appropriate length from \(J\). For an indiscernible sequence \((\bar a_i)_{i\in J}\), we often call the elements \(\bar a_i\) its \emph{entries} or \emph{rows} and its projections to one tuple coordinate its \emph{columns}.

\begin{fact}[Section~1.1.1 of \cite{Simon2015GuideNIP}]\label{fact:indiscernible-extraction}
    Let \(I\) be an infinite sequence of tuples of the same sorts and lengths and let \(J\) be an infinite linear order. There is a sequence indexed by \(J\) which is indiscernible over \(A\) and realizes the EM-type of \(I\) over \(A\).
\end{fact}

\begin{definition}[Dependence, Lemma~2.7 in \cite{Simon2015GuideNIP}, Claim~2.1 in \cite{KaplanSimon2014Witnessing}]\label{def:dependent}
    Let \(A\) be small and let \(\varphi(\bar x;\bar y)\) be an \(\fulllang(A)\)-formula. For a tuple \(\bar b\) and an \(A\)-indiscernible sequence \(I = (\bar a_i)_{i<\omega}\), we say that \(\varphi(\bar x;\bar b)\) \emph{alternates} on \(I\) if
    \[
        \varphi(\bar a_i;\bar b)\quad\Longleftrightarrow\quad i\text{ is even}.
    \]

    We say that \(\varphi(\bar x;\bar y)\) has the \emph{independence property} (IP) if there is a tuple \(\bar b\) such that \(\varphi(\bar x;\bar b)\) alternates on an \(A\)-indiscernible sequence.
    Otherwise, we call \(\varphi(\bar x;\bar y)\) \emph{dependent}, or \emph{NIP}.

    A set \(\namedset\) of tuples is \emph{dependent}, or \emph{NIP} over a small set \(A\), if there is no \(\fulllang(A)\)-formula \(\varphi(\bar x;\bar y)\) and \(\bar b \in \namedset\) such that \(\varphi(\bar x;\bar b)\) alternates on an \(A\)-indiscernible sequence. A partial type \(p(\bar y)\) over \(A\) is \emph{dependent}, or \emph{NIP}, if the set \(\{\bar b \mid \bar b \models p\}\) is dependent over \(A\).

    A theory \(\fulltheory\) is \emph{dependent}, or \emph{NIP}, if \(\fullmonster^{<\omega}\) is dependent over \(\emptyset\).
\end{definition}

\begin{example}\label{ex:ip-examples}
    One easily sees that \(\theory{\N,*}\) and \(\theory{\Z,*}\) have IP.
\end{example}

\begin{fact}[Claim~2.1 and Fact~2.4 in \cite{KaplanSimon2014Witnessing}]\label{lem:dependent-trace-no-alternation}
    Let \(p(\bar y)\) be dependent over \(A\), let \(I\) be indiscernible over \(B\supseteq A\), and let \(\bar q\) be a small tuple of realizations of \(p\). Every formula over \(B\bar q\) has finite alternation on \(I\), that is, there is a finite bound on the length of an increasing subsequence on which its truth values alternate.
\end{fact}

\begin{fact}[Lemma~2.1 in \cite{JahnkeSimon2019NIPHenselian}]\label{fact:stably-embedded-dependent}
    Suppose that \(\namedset\) is \(\emptyset\)-definable and stably embedded in \(\fulltheory\). If \(\indstruc{\namedset}{\fulltheory}\) is NIP, then \(\namedset\) is dependent in \(\fulltheory\).
\end{fact}

\begin{fact}[Lemmas~2.5 and~2.7 and Proposition~2.11 in \cite{Simon2015GuideNIP}, Lemma~2.32 in \cite{SotoMoreno2026Fragments}]\label{fact:singleton-ip-parameter}
    The theory \(\fulltheory\) is NIP if and only if every \(\fulllang\)-formula \(\varphi(\bar x;y)\) with \(\sizeof{y}=1\) is NIP, equivalently if every \(\fulllang\)-formula \(\varphi(x;\bar y)\) with \(\sizeof{x}=1\) is NIP.

    If \(\fulltheory\) has IP, there are an \(\fulllang\)-formula \(\varphi(\bar x;y)\), a singleton \(b\), and an indiscernible sequence \((\bar a_i)_{i<\omega}\) such that \(\varphi(\bar a_i;b)\) holds if and only if \(i\) is even, and \((\bar a_{2i}\bar a_{2i+1})_{i<\omega}\) is indiscernible over \(b\).
\end{fact}

\subsection{Distality}

For a sequence indexed by \(\Q\), we call the subsequence on \(\Q\setminus\{0\}\) its \emph{punctured sequence}.

\begin{definition}[Co-distality, Definition~4.21 and Remark~4.24 in \cite{EstevanKaplan2021NonForking}]\label{def:distal}
    A set \(\namedset\) of tuples is \emph{co-distal} over a small set \(A\) if, for every \(\bar b \in \namedset\) and every \(A\)-indiscernible sequence \((\bar a_i)_{i\in\Q}\) of tuples from \(\fullmonster\), indiscernibility of the punctured sequence over \(A\bar b\) implies indiscernibility of the whole sequence over \(A\bar b\). A partial type \(p(\bar y)\) over \(A\) is \emph{co-distal} if \(\{\bar b \mid \bar b \models p\}\) is co-distal over \(A\). We call a theory \(\fulltheory\) \emph{distal} if \(\fullmonster^{<\omega}\) is co-distal over \(\emptyset\).
\end{definition}

When \(\fulltheory\) is NIP, after naming the base, the definition of a co-distal partial type agrees with that of a distal partial type in Section~2.4 of \cite{OnshuusSimon2021Rosy}, by Lemma~2.37 and the proof of Lemma~2.38 there (see also Definition~2.4 in \cite{Nell2019DistalPairs}). However, \emph{we do not generally assume the ambient theory to be NIP in our definition of co-distality.}

\begin{example}[Examples of distal theories, Examples~4.28 and~9.20 and Proposition~A.2 in \cite{Simon2015GuideNIP}]\label{ex:examples-distal}
    O-minimal theories and dp-minimal linear orders, in particular the theory of any linear order expanded by unary predicates, are distal.
\end{example}

\begin{lemma}[Proposition~4.25 in \cite{EstevanKaplan2021NonForking}]\label{lem:distal-type-dependent}
    Every co-distal partial type is dependent.
\end{lemma}

\begin{proof}
    Let \(p(\bar y)\) be co-distal over \(A\) and suppose that \(p\) is not dependent. By \autoref{def:dependent}, take \(\bar b\models p\), an \(A\)-indiscernible sequence \((\bar a_i)_{i<\omega}\), and an \(\fulllang(A)\)-formula \(\varphi(\bar x;\bar y)\) such that \(\varphi(\bar a_i;\bar b)\) holds exactly at the even indices. By \autoref{fact:indiscernible-extraction}, choose an \(A\bar b\)-indiscernible sequence \((\bar u_i,\bar v_i)_{i\in\Q}\) realizing the EM-type over \(A\bar b\) of \((\bar a_{2i},\bar a_{2i+1})_{i<\omega}\). Reading the pairs in order gives an \(A\)-indiscernible sequence since the pairs have the original EM-type over \(A\), and \(\varphi(\bar u_i;\bar b)\) and \(\neg\varphi(\bar v_i;\bar b)\) hold for all \(i\).

    Take \(\bar u_i\) at every index except \(0\), where we take \(\bar v_0\). The resulting sequence is still \(A\)-indiscernible, and its punctured sequence is indiscernible over \(A\bar b\) since the pairs are. Yet \(\varphi(\bar x;\bar b)\) fails exactly at \(0\), contradicting co-distality of \(p\).
\end{proof}

\begin{lemma}[Finite tuples from a dependent or co-distal set]\label{lem:tameness-finite-powers}
    Let \(\namedset\) be type-definable over \(A\). Then \(\namedset\) is dependent, respectively co-distal, over \(A\) if and only if \(\namedset^n\) is so for every \(n\geq1\).
\end{lemma}

\begin{proof}
    For dependence, apply \autoref{lem:dependent-trace-no-alternation} to the partial type defining \(\namedset\): a formula with parameters from a finite tuple of realizations cannot alternate on an \(A\)-indiscernible sequence. For co-distality, let \(\bar b_1,\ldots,\bar b_n\in\namedset\), and let \((\bar a_i)_{i\in\Q}\) be \(A\)-indiscernible with punctured sequence indiscernible over \(A\bar b_1\cdots\bar b_n\). Suppose inductively that the whole sequence is indiscernible over \(A\bar b_1\cdots\bar b_{k-1}\). Append \(\bar b_1\cdots\bar b_{k-1}\) to each row and apply co-distality of \(\namedset\) over \(A\) with parameter \(\bar b_k\). The whole sequence is then indiscernible over \(A\bar b_1\cdots\bar b_k\). This proves the forward implication, and the converse follows by taking \(n=1\).
\end{proof}

\begin{fact}[Proposition~1.10 and Corollary~1.11 in \cite{AschenbrennerChernikovGehretZiegler2022Distality}]\label{lem:distal-witness}
    The following are equivalent:
    \begin{itemize}
        \item The theory \(\fulltheory\) is not distal.
        \item There are an indiscernible sequence \((a_i)_{i\in\Q}\) of singletons, a finite tuple \(\bar b\), and a partitioned \(\fulllang\)-formula \(\varphi(x;\bar y)\) with \(\sizeof{x}=1\) such that the punctured sequence is indiscernible over \(\bar b\) and
        \[
        \varphi(a_i;\bar b)\quad\Longleftrightarrow\quad i\neq0.
        \]
        \item There are an indiscernible sequence \((\bar a_i)_{i\in\Q}\) of finite tuples, a singleton \(b\), and an \(\fulllang\)-formula \(\varphi(\bar x;y)\) such that the punctured sequence is indiscernible over \(b\) and \[
        \varphi(\bar a_i;b)\quad\Longleftrightarrow\quad i\neq0.
        \]
    \end{itemize}
\end{fact}

To obtain the singleton parameter in the third item, start with the tuple of parameters in the second item and take its shortest initial segment over which indiscernibility fails. Append all but its last entry \(b\) to each entry. Choose an increasing tuple of entries witnessing the failure over \(b\). Keep its entries of index different from \(0\) fixed and append them to each entry in a smaller interval around \(0\) which omits their indices. The witnessing formula, with the appropriate sign, now separates the middle entry from every other entry.

\begin{fact}[Proposition~1.17 in \cite{AschenbrennerChernikovGehretZiegler2022Distality}]\label{fact:distal-induced-parameters}
    Suppose that \(\fulltheory\) is NIP, \(\namedset\) is \(\emptyset\)-definable, and \(\indstruc{\namedset}{\fulltheory}\) is distal. Let \((\bar a_i)_{i\in\Q}\) be an indiscernible sequence and let \(\bar b\) be a finite tuple from \(\namedset\). If \((\bar a_i)_{i\neq0}\) is indiscernible over \(\bar b\), then \((\bar a_i)_{i\in\Q}\) is indiscernible over \(\bar b\).
\end{fact}

\begin{lemma}\label{lem:distal-set-induced}
    Let \(\namedset\) be \(\emptyset\)-definable in \(\fulltheory\). If \(\namedset\) is co-distal in \(\fulltheory\), then \(\indstruc{\namedset}{\fulltheory}\) is distal. If \(\fulltheory\) is NIP, the converse holds as well.
\end{lemma}

\begin{proof}
    If \(\indstruc{\namedset}{\fulltheory}\) is not distal, take a witness as in \autoref{lem:distal-witness} in the saturated induced structure, with parameter \(\bar b\in\namedset\). Each parameter-free ambient formula restricts to a basic relation on the appropriate power of \(\namedset\), so induced types of tuples from \(\namedset\) determine their ambient types, also over \(\bar b\). Conversely, every formula of the induced structure translates to an ambient formula by restricting quantifiers to \(\namedset\). Thus the same sequence witnesses that \(\namedset\) is not co-distal in \(\fulltheory\). If \(\fulltheory\) is NIP, the converse is \autoref{fact:distal-induced-parameters}.
\end{proof}

\begin{definition}[Weak semi-equation, Definition~1.2 and Remark~2.1 in \cite{ChernikovMennen2025SemiEquational}]\label{def:weak-semi-equation}
    A partitioned \(\fulllang\)-formula \(\theta(\bar z;\bar y)\) is a \emph{weak semi-equation} if, whenever \((\bar c_i)_{i\in\Q}\) is indiscernible, its punctured sequence is indiscernible over a tuple \(\bar b\), and \(\theta(\bar c_i;\bar b)\) holds for every \(i\neq0\), we also have \(\theta(\bar c_0;\bar b)\).
\end{definition}

\begin{fact}[Proposition~2.10(1) and Remark~4.4 in \cite{ChernikovMennen2025SemiEquational}]\label{fact:weak-semi-equations-nip}
    Every weak semi-equation is NIP. In a distal theory, every partitioned formula is a weak semi-equation. In particular, every distal theory is NIP.
\end{fact}

\begin{fact}[Example~3.7 in \cite{Simon2015GuideNIP}, Fact~1.14, Lemma~1.15, and Corollary~1.27 in \cite{AschenbrennerChernikovGehretZiegler2022Distality}, \cite{ConantDElbeeHaleviJimenezRideauKikuchi2025Enriching}]\label{fact:basic-tameness-preservation}
    Definitional expansions and naming parameters preserve NIP and distality in both directions. If \(\fulltheory\) is NIP, respectively distal, then so is \(\indstruc{\namedset}{\fulltheory}\) for any \(\emptyset\)-definable set \(\namedset\). \(\fulltheory^{eq}\) is distal if and only if \(\fulltheory\) is, so bi-interpretations preserve NIP and distality in both directions.
\end{fact}

\begin{fact}[Lemma~6.5 in \cite{ChernikovMennen2025SemiEquational}]\label{fact:code-extension}
    Suppose that \(\fulltheory\) is NIP, \(\namedset\) is \(\emptyset\)-definable, and \(\indstruc{\namedset}{\fulltheory}\) is distal. Let \((\bar a_i)_{i\in\Q}\) be indiscernible and let its punctured sequence be indiscernible over \(\bar b\). Given a small tuple \(\bar q\) from \(\namedset\), there are tuples \(\bar q_i\) from \(\namedset\) such that
    \begin{enumerate}
        \item \(\bar a_i\bar q_i\equiv_{\bar b}\bar a_1\bar q\) for every \(i\neq0\),
        \item \((\bar a_i\bar q_i)_{i\in\Q}\) is indiscernible, and its punctured sequence is indiscernible over \(\bar b\).
    \end{enumerate}
\end{fact}

For \(\bar q\) of finite length \(k\), apply the cited lemma to \(\namedset^k\). \(\indstruc{\namedset^k}{\fulltheory}\) is the one induced on \(k\)-tuples in \(\indstruc{\namedset}{\fulltheory}\), and hence is distal by \autoref{fact:basic-tameness-preservation}. The statement for small tuples follows by compactness.

\subsection{Preliminaries about Presburger arithmetic}

For us \(\N =\{0,1,2,...\}\). Presburger arithmetic is the theory of the structure \(\natpresstruc \coloneqq (\N,+,<)\). The structure \(\natpresstruc\) is bi-interpretable with the structure \(\presstruc \coloneqq (\Z,+,<)\).

\begin{fact}[Section~1 and Theorem~1 of \cite{CluckersPresburger}]\label{fact:presburger-qe}
    Every Presburger formula is equivalent to a Boolean combination of integer-linear inequalities in finitely many variables and atoms of the form \((x \equiv i \textnormal{ mod } m)\) with \(m \geq 2\) and \(i<m\). Every Presburger-definable subset of \(\N\) is a finite union of intersections of intervals with residue classes. The same holds for Presburger arithmetic with domain \(\Z\).
\end{fact}

\begin{lemma}\label{lem:bi-interpetability}
    Let \((W_i)_{i \in I}\) be relations on \(\N\). Then \((\natpresstruc,(W_i)_{i \in I})\) is bi-interpretable with \((\presstruc,(W_i)_{i \in I})\).
\end{lemma}

\begin{proof}
    In \((\presstruc,(W_i)_{i\in I})\), the nonnegative elements with the restricted operations and relations give \((\natpresstruc,(W_i)_{i\in I})\). Conversely, interpret the integers on \(\N^2/{\sim}\), where \((a,b)\sim(c,d)\) if \(a+d=c+b\), and write \([a,b]\) for the class of \((a,b)\). Addition and order are defined by \([a,b]+[c,d]=[a+c,b+d]\) and \([a,b]<[c,d]\) if \(a+d<c+b\). For \(W_i\) of arity \(k\), define \(W_i([a_1,b_1],\ldots,[a_k,b_k])\) by the existence of \(n_1,\ldots,n_k\in\N\) such that \(a_j=b_j+n_j\) for every \(j\) and \(W_i(n_1,\ldots,n_k)\). The two compositions are definably isomorphic to the original structures via \(n\mapsto[n,0]\) and \([a,b]\mapsto a-b\), respectively. These maps preserve the additional relations, so the interpretations form a bi-interpretation.
\end{proof}

\section{General criteria for NIP and distality}\label{sec:abstract-criteria}

Let \(\fulltheory\) be a complete \(\fulllang\)-theory, let \(\smalllang\subseteq\fulllang\), let \(\smalltheory\coloneqq\fulltheory\res\smalllang\), and let \(\namedset\) be an \(\emptyset\)-definable set in \(\fulltheory\). We work in \(\fullmonster\). If \(\namedset\) is a set of tuples, membership in a model or in algebraic closure is understood coordinatewise.

\begin{definition}[Resolved tuples]\label{def:resolved-tuples}
    Let \(\struc\preccurlyeq\fullmonster\) be small with universe \(\domain\). We call \(\bar b/\domain\) \emph{resolved (over \(\namedset\))} if
    \[
        \acl{\domain\bar b}\cap\namedset=\namedset(\struc).
    \]
\end{definition}

\begin{definition}[Resolution conditions]\label{def:resolution-conditions}
    Let \(\struc\preccurlyeq\fullmonster\) have size at most \(\sizeof{\fulltheory}+\aleph_0\). We say that a set \(\Gamma(\bar y)\) of formulae over \(\domain\) \emph{generates} a complete type \(p(\bar y)\) over \(\domain\) if \(\Gamma\subseteq p\) and \(\Gamma\vdash p\).

    Let \(b\) be a singleton such that \(b/\domain\) is resolved.
    \begin{itemize}
        \item \(\resnip\) holds if, for all such \(\struc\) and \(b\), either \(\tp{b}{\domain}{\fulltheory}\) is dependent or \(\tp{b}{\domain}{\fulltheory}\) is generated by instances over \(\domain\) of NIP formulae.
        \item \(\resdist\) holds if, for all such \(\struc\) and \(b\), either \(\tp{b}{\domain}{\fulltheory}\) is co-distal or \(\tp{b}{\domain}{\fulltheory}\) is generated by instances over \(\domain\) of weak semi-equations.
        \item \(\resol{\smalltheory}\) holds if, for all such \(\struc\) and \(b\), \(\tp{b}{\domain}{\smalltheory}\vdash \tp{b}{\domain}{\fulltheory}\).
    \end{itemize}
    In the first two items, an instance over \(\domain\) has the form \(\theta(\bar m;y)\), where \(\bar m\) is a tuple from \(\domain\) and the parameter-free \(\fulllang\)-formula \(\theta(\bar z;y)\) is NIP, respectively a weak semi-equation.
\end{definition}

By \autoref{lem:distal-type-dependent} and \autoref{fact:weak-semi-equations-nip}, \(\resdist\) implies \(\resnip\). If \(\resol{\smalltheory}\) holds, we can take \(\Gamma=\tp{b}{\domain}{\smalltheory}\). Thus, if \(\smalltheory\) is NIP, we obtain \(\resnip\). If \(\smalltheory\) is distal, we obtain both \(\resnip\) and \(\resdist\). Indeed, the sequence and its puncture in \autoref{def:weak-semi-equation} retain their respective indiscernibilities in the reduct, so every \(\smalllang\)-formula, with either sign, satisfies the cut condition.

\subsection{The NIP criterion}\label{subsec:nip-criterion}

\begin{restatable}[NIP criterion]{proposition}{nipcriterion}\label{prop:nip-criterion}
    The theory \(\fulltheory\) is NIP if and only if \(\namedset\) is dependent in \(\fulltheory\) and \(\resnip\) holds.
\end{restatable}

If \(\fulltheory\) is NIP, then every partial type is dependent, which gives the forward implication. For the converse we follow the proof of Theorem~2.3 in \cite{JahnkeSimon2019NIPHenselian} (cf.\ also Definition~2.34 and the proof of Proposition~2.35 in \cite{SotoMoreno2026Fragments}).

We call a sequence \((\bar a_i)_{i<\omega}\) \emph{indiscernible over \(\bar b\) with respect to order and parity} if two increasing tuples of indices of the same length and with the same parities give tuples of the same type over \(\bar b\). Put \(\tau(2i)=4i\) and \(\tau(2i+1)=4i+3\). If \((\bar a_{2i}\bar a_{2i+1})_{i<\omega}\) is indiscernible over \(\bar b\), then \((\bar a_{\tau(i)})_{i<\omega}\) is indiscernible over \(\bar b\) with respect to order and parity. Indeed, its entries come from distinct blocks, and parity specifies the coordinate in each block.

\begin{restatable}[Alternating insertion, cf.\ Lemma~2.2 in \cite{JahnkeSimon2019NIPHenselian} and Fact~2.28 in \cite{SotoMoreno2026Fragments}]{lemma}{alternatinginsertion}\label{lem:gap-filling}
    Suppose that \(\namedset\) is dependent in \(\fulltheory\). Let \((\bar a_i)_{i<\omega}\) be indiscernible and let \(\bar q_{2i}\) be tuples from \(\namedset\) of a common small length. Suppose that both \((\bar a_{2i}\bar a_{2i+1})_{i<\omega}\) and \((\bar a_{2i}\bar q_{2i})_{i<\omega}\) are indiscernible over \(\bar b\). There are tuples \(\bar a'_i\) and tuples \(\bar q_{2i+1}\) from \(\namedset\) such that
    \begin{enumerate}
        \item \(\bar a'_{2i}=\bar a_{2i}\) for all \(i<\omega\), and \((\bar a'_i)_{i<\omega}\equiv_{\bar b}(\bar a_{\tau(i)})_{i<\omega}\);
        \item \((\bar a'_i\bar q_i)_{i<\omega}\) is indiscernible and is indiscernible over \(\bar b\) with respect to order and parity.
    \end{enumerate}
\end{restatable}

The proof of \autoref{lem:gap-filling} is given in \autoref{app:alternating-insertion}.

\begin{restatable}[Extending an alternating sequence to models, cf.\ Lemma~2.33 in \cite{SotoMoreno2026Fragments}]{lemma}{alternatingmodelenlargement}\label{lem:alternating-model-enlargement}
    Let \((\bar a_i)_{i<\omega}\) be indiscernible and indiscernible over \(\bar b\) with respect to order and parity. There are small elementary submodels \(\struc_i\preccurlyeq\fullmonster\) enumerated by tuples \(\bar m_i\) beginning with \(\bar a_i\) such that \((\bar m_i)_{i<\omega}\) has both indiscernibility properties. We may take \(\sizeof{\bar m_i}\leq \sizeof{\fulltheory}+\sizeof{\bar a_0}+\aleph_0\).
\end{restatable}

\begin{proof}
    Fix an enumeration beginning with \(\bar a_0\) of an elementary submodel of size at most \(\sizeof{\fulltheory}+\sizeof{\bar a_0}+\aleph_0\), and copy it over each \(\bar a_i\) by an automorphism. By \autoref{fact:indiscernible-extraction}, choose an indiscernible sequence realizing the EM-type of the resulting sequence over \(\emptyset\). Its projection has the original sequence type, so we can send the projected entries back to \((\bar a_i)_{i<\omega}\) by an automorphism. The enlarged entries now form an indiscernible sequence. By \autoref{fact:indiscernible-extraction}, choose a \(\bar b\)-indiscernible sequence realizing the EM-type of their consecutive pairs over \(\bar b\), then flatten that sequence and consider the subsequence indexed by \(\tau\). This sequence is indiscernible and indiscernible over \(\bar b\) with respect to order and parity. The projection has the original type over \(\bar b\) by the assumed indiscernibility with respect to order and parity, so an automorphism over \(\bar b\) restores the given entries. Each enlarged entry still enumerates an elementary submodel, since it has the type of the initial enumeration.
\end{proof}

\begin{restatable}[Alternating resolution]{lemma}{alternatingresolution}\label{lem:alternating-resolution}
    Suppose that \(\namedset\) is dependent in \(\fulltheory\). Let \((\bar a_i)_{i<\omega}\) be indiscernible and indiscernible over \(\bar b\) with respect to order and parity. Then there are elementary submodels \(\mathcal N_i\preccurlyeq\fullmonster\) with enumerations \(\bar n_i\) of common length such that
    \begin{itemize}
        \item each \(\bar n_i\) begins with \(\bar a_i\),
        \item \((\bar n_i)_{i<\omega}\) is indiscernible,
        \item \((\bar n_i)_{i<\omega}\) is indiscernible over \(\bar b\) with respect to order and parity,
        \item \(\bar b/N_{2i}\) is resolved for all \(i<\omega\).
    \end{itemize}
    We may take \(\sizeof{\bar n_i}\leq\sizeof{\fulltheory}+\sizeof{\bar a_0}+\sizeof{\bar b}+\aleph_0\).
\end{restatable}

\begin{proof}
    Put \(\mu\coloneqq\sizeof{\fulltheory}+\sizeof{\bar a_0}+\sizeof{\bar b}+\aleph_0\). By \autoref{lem:alternating-model-enlargement}, take elementary submodels \(\struc_i^0\) enumerated by \(\bar m_i^0\) beginning with \(\bar a_i\) and having both indiscernibility properties. Suppose that we have constructed \(\struc_i^n\) with such enumerations \(\bar m_i^n\) of length at most \(\mu\).

    Let \(\bar q\) enumerate \(\acl{\domain_0^n\bar b}\cap\namedset\), which has size at most \(\mu\). Take conjugates of \(\bar m_0^n\bar q\) over \(\bar b\) at all even entries. By \autoref{fact:indiscernible-extraction}, choose a \(\bar b\)-indiscernible sequence realizing the EM-type of the resulting even entries over \(\bar b\). Their projection has the type over \(\bar b\) of the original even entries. Send the projection back by an automorphism over \(\bar b\), and write \(\bar q_{2i}\) for the attached tuples. Thus \((\bar m_{2i}^n\bar q_{2i})_{i<\omega}\) is indiscernible over \(\bar b\). Each \(\bar q_{2i}\) enumerates \(\acl{\domain_{2i}^n\bar b}\cap\namedset\), since the type of one entry together with its enumeration over \(\bar b\) was preserved.

    Apply \autoref{lem:gap-filling} to these tuples. The projected sequence has the same type over \(\bar b\) as \((\bar m_{\tau(i)}^n)_{i<\omega}\), hence as \((\bar m_i^n)_{i<\omega}\). Restore the latter projection by an automorphism over \(\bar b\). On each even entry the transported tuple still enumerates \(\acl{\domain_{2i}^n\bar b}\cap\namedset\), by invariance of algebraic closure. By \autoref{lem:alternating-model-enlargement}, enlarge the resulting tuples \(\bar m_i^n\bar q_i\) to enumerations \(\bar m_i^{n+1}\) of elementary submodels \(\struc_i^{n+1}\). The new enumerations have length at most \(\mu\). In particular, \(\struc_i^n\preccurlyeq\struc_i^{n+1}\), each \(\bar m_i^n\) is an initial subtuple of \(\bar m_i^{n+1}\), and
    \[
        \acl{\domain_{2i}^n\bar b}\cap\namedset\subseteq \domain_{2i}^{n+1}.
    \]

    Put \(\mathcal N_i=\bigcup_{n<\omega}\struc_i^n\) and \(\bar n_i=\bigcup_{n<\omega}\bar m_i^n\). The elementary chain theorem gives \(\mathcal N_i\preccurlyeq\fullmonster\), and each enumeration still has length at most \(\mu\). Every formula uses only finitely many coordinates, so both indiscernibility properties pass to \((\bar n_i)_{i<\omega}\). By finite character of algebraic closure,
    \[
        \acl{N_{2i}\bar b}\cap\namedset=\bigcup_{n<\omega}\bigl(\acl{\domain_{2i}^n\bar b}\cap\namedset\bigr)\subseteq N_{2i}.
    \]
    This gives resolution.
\end{proof}

\begin{proof}[Proof of \autoref{prop:nip-criterion}]
    Suppose that \(\fulltheory\) has IP. By \autoref{fact:singleton-ip-parameter}, take an indiscernible sequence \((\bar a_i)_{i<\omega}\), a singleton \(b\) and a formula \(\varphi(\bar x,y)\) such that \(\varphi(\bar a_i,b)\) holds exactly at the even indices and \((\bar a_{2i}\bar a_{2i+1})_{i<\omega}\) is indiscernible over \(b\). Consider \((\bar a_{\tau(i)})_{i<\omega}\) and reindex it by \(\omega\). Our formula still alternates on this sequence and \autoref{lem:alternating-resolution} applies to it. Let \(\bar n_i\) enumerate the resulting models \(\mathcal N_i\), and put \(p(y)\coloneqq\tp{b}{N_0}{\fulltheory}\). Since \(\bar a_0\) is finite and \(b\) is a singleton, we may assume \(\sizeof{N_0}\leq\sizeof{\fulltheory}+\aleph_0\). Also \(b/N_0\) is resolved, so \(\resnip\) applies to \(p\).

    First suppose that \(p\) is generated by instances of NIP formulae. Indiscernibility makes the coordinate map \(f:N_0\to N_1\), sending each coordinate of \(\bar n_0\) to the corresponding coordinate of \(\bar n_1\), elementary. For every generating instance \(\theta(\bar e_0;y)\), let \(\bar e_i\) be the corresponding subtuple of \(\bar n_i\). If \(\neg\theta(\bar e_1;b)\), then \(\theta(\bar e_i;b)\) alternates along an indiscernible sequence by indiscernibility over \(b\) with respect to order and parity. This contradicts NIP of \(\theta\). Thus \(b\) satisfies the image of each generator under \(f\), hence realizes \(f(p)\). In particular \(\varphi(\bar a_1,b)\) holds, a contradiction.

    Now suppose that \(p\) is dependent. The tail \((\bar a_i)_{0<i<\omega}\) is indiscernible over \(N_0\), since the full sequence of enumerations is indiscernible and \(\bar n_0\) enumerates \(N_0\). By \autoref{def:dependent}, \(\varphi(\bar a_i;b)\) cannot alternate infinitely often on this tail, a contradiction.
\end{proof}

\subsection{The distality criterion}\label{subsetc:abstract-distaility-criterion}

\begin{restatable}[Distality criterion]{proposition}{distalitycriterion}\label{prop:distality-criterion}\label{cor:distality-criterion}
    The theory \(\fulltheory\) is distal if and only if \(\namedset\) is co-distal in \(\fulltheory\) and \(\resdist\) holds.
\end{restatable}

If \(\fulltheory\) is distal, every partial type over a small set \(A\) is co-distal by the one-cut characterization after naming \(A\). This gives the forward implication.

\begin{restatable}[Extending the entries at a cut to models]{lemma}{cutmodelenlargement}\label{lem:cut-model-enlargement}
    Suppose that \(\fulltheory\) is NIP. Let \((\bar a_i)_{i\in\Q}\) be indiscernible and \((\bar a_i)_{i\in\Q\setminus\{0\}}\) indiscernible over a finite tuple \(\bar b\). There are elementary submodels \(\struc_i\preccurlyeq\fullmonster\), enumerated by \(\bar m_i\) beginning with \(\bar a_i\), such that \((\bar m_i)_{i\in\Q}\) is indiscernible and \((\bar m_i)_{i\in\Q\setminus\{0\}}\) is indiscernible over \(\bar b\). We may take \(\sizeof{\bar m_i}\leq \sizeof{\fulltheory}+\sizeof{\bar a_0}+\aleph_0\).
\end{restatable}

The proof of \autoref{lem:cut-model-enlargement} is given in \autoref{app:cut-enlargement}.

\begin{restatable}[Cut resolution]{lemma}{cutresolution}\label{lem:cut-resolution}
    Suppose that \(\fulltheory\) is NIP and \(\indstruc{\namedset}{\fulltheory}\) is distal. Let \((\bar a_i)_{i\in\Q}\) be indiscernible and \((\bar a_i)_{i\in\Q\setminus\{0\}}\) indiscernible over a finite tuple \(\bar b\). Then there are elementary submodels \(\mathcal N_i\preccurlyeq\fullmonster\) with enumerations \(\bar n_i\) of common length such that
    \begin{itemize}
        \item each \(\bar n_i\) begins with \(\bar a_i\),
        \item \((\bar n_i)_{i\in\Q}\) is indiscernible,
        \item \((\bar n_i)_{i\in\Q\setminus\{0\}}\) is indiscernible over \(\bar b\),
        \item \(\bar b/N_i\) is resolved for every \(i\neq0\).
    \end{itemize}
    We may take \(\sizeof{N_i}\leq\sizeof{\fulltheory}+\sizeof{\bar a_0}+\aleph_0\).
\end{restatable}

\begin{proof}
    Put \(\mu\coloneqq\sizeof{\fulltheory}+\sizeof{\bar a_0}+\aleph_0\). By \autoref{lem:cut-model-enlargement} there are models \(\struc_i^0\), enumerated by \(\bar m_i^0\) beginning with \(\bar a_i\), with the two indiscernibility properties and \(\sizeof{\bar m_i^0}\leq\mu\).

    Suppose that \(\struc_i^n\) and \(\bar m_i^n\) have been constructed. Let \(\bar q\) enumerate \(\acl{\domain_1^n\bar b}\cap\namedset\). By \autoref{fact:code-extension}, there are tuples \(\bar q_i\) from \(\namedset\) such that \((\bar m_i^n\bar q_i)_{i\in\Q}\) has both indiscernibility properties and
    \[
        \bar m_i^n\bar q_i\equiv_{\bar b}\bar m_1^n\bar q\qquad(i\neq0).
    \]
    An automorphism over \(\bar b\) taking \(\bar m_1^n\bar q\) to \(\bar m_i^n\bar q_i\) sends \(\acl{\domain_1^n\bar b}\cap\namedset\) onto \(\acl{\domain_i^n\bar b}\cap\namedset\). Thus \(\bar q_i\) enumerates \(\acl{\domain_i^n\bar b}\cap\namedset\) for each \(i\neq0\).

    Since \(\sizeof{\acl{\domain_1^n\bar b}\cap\namedset}\leq\mu\), we may take \(\sizeof{\bar q}\leq\mu\). Apply \autoref{lem:cut-model-enlargement} to the tuples \(\bar m_i^n\bar q_i\) to obtain enumerations \(\bar m_i^{n+1}\) of length at most \(\mu\) beginning with these tuples. The models \(\struc_i^{n+1}\) that they enumerate satisfy
    \[
        \struc_i^n\preccurlyeq\struc_i^{n+1},
        \qquad \acl{\domain_i^n\bar b}\cap\namedset\subseteq \domain_i^{n+1}\quad(i\neq0).
    \]
    Put \(\mathcal N_i\coloneqq\bigcup_{n<\omega}\struc_i^n\) and \(\bar n_i\coloneqq\bigcup_{n<\omega}\bar m_i^n\). Each \(\mathcal N_i\) is elementary by the elementary chain theorem, and each formula on the enumerations uses only finitely many coordinates. Hence both indiscernibility properties pass to the limit. For \(i\neq0\), finite character of algebraic closure gives
    \[
        \acl{N_i\bar b}\cap\namedset=\bigcup_{n<\omega}\bigl(\acl{\domain_i^n\bar b}\cap\namedset\bigr)\subseteq N_i,
    \]
    as required.
\end{proof}

\begin{proof}[Proof of \autoref{prop:distality-criterion}]
    Suppose the two conditions hold. By \autoref{lem:distal-type-dependent}, \(\namedset\) is dependent. Since \(\resdist\) implies \(\resnip\), \autoref{prop:nip-criterion} gives that \(\fulltheory\) is NIP. Moreover, \(\indstruc{\namedset}{\fulltheory}\) is distal by \autoref{lem:distal-set-induced}.

    Suppose towards a contradiction that \(\fulltheory\) is not distal. By \autoref{lem:distal-witness}, take a singleton \(b\), an indiscernible sequence \((\bar a_i)_{i\in\Q}\) of finite tuples whose punctured sequence is indiscernible over \(b\), and a formula \(\varphi(\bar x,y)\) such that
    \[
        \varphi(\bar a_i,b)\quad\Longleftrightarrow\quad i\neq0. \qquad (*)
    \]
    We apply \autoref{lem:cut-resolution} to this sequence, take \(\sizeof{N_i}\leq\sizeof{\fulltheory}+\aleph_0\), and fix \(s=-2\). Since \(b/N_s\) is resolved, \(\resdist\) applies to \(p(y)\coloneqq\tp{b}{N_s}{\fulltheory}\). Suppose first that \(p\) is co-distal over \(N_s\). The sequence \((\bar n_i)_{-1<i<1}\) is indiscernible over \(N_s\) and indiscernible off zero over \(N_sb\). By co-distality of \(p\) over \(N_s\), the full interval is indiscernible over \(N_sb\), contradicting \((*)\).

    In the other case of \(\resdist\), take a set \(\Gamma(y)\subseteq p(y)\) of instances generating \(p(y)\), each of the form \(\theta(\bar e_s;y)\) with \(\bar e_s\) from \(N_s\) and \(\theta(\bar z;y)\) a weak semi-equation. For each \(i\), let \(f_i:N_s\to N_i\) be the canonical coordinate map and set \(\bar e_i\coloneqq f_i(\bar e_s)\). Since \(b\) satisfies the instance at \(s\), punctured indiscernibility gives \(\theta(\bar e_i;b)\) for all \(i\neq0\). The sequence \((\bar e_i)_{i\in\Q}\) is indiscernible and its punctured sequence is indiscernible over \(b\). Weak semi-equationality gives \(\theta(\bar e_0;b)\). Hence \(b\models f_0(\Gamma)\). Indiscernibility makes \(f_0\) partial elementary, so \(f_0(\Gamma)\vdash f_0(p)\). In particular, \(\varphi(\bar a_s,y)\in p\) gives \(\varphi(\bar a_0,b)\), again a contradiction.
\end{proof}

\begin{remark}
    The second alternative in each of the first two resolution conditions in \autoref{def:resolution-conditions} can occur even when the first fails. For example, take a dense linear order without endpoints and a surjection \(\pi\) onto it whose fibers are infinite pure sets. Name one point of the order and take its singleton as \(\namedset\), so every tuple over a model is resolved. If \(\pi(b)\) lies above all order elements of \(\domain\), the instances \(d<\pi(y)\) for those elements \(d\) generate \(\tp{b}{\domain}{\fulltheory}\). The formula \(z<\pi(y)\) is a weak semi-equation since an indiscernible sequence of order elements is monotone or constant. Take a sequence \((b_i)_{i\in\Q}\) of distinct points of the fiber with \(b_0=b\). It is indiscernible over \(\domain\) and its punctured sequence is indiscernible over \(\domain b\), but equality to \(b\) distinguishes the middle point. Thus the type is not co-distal. Giving each fiber a random graph, with no edges between fibers, leaves the same generators. In the fiber of \(b\), choose distinct pairwise nonadjacent points \((c_i)_{i<\omega}\) such that the graph relation \(R(c_i,b)\) holds exactly at the even indices. This sequence is indiscernible over \(\domain\), so the resulting type is not dependent.

    We do not know whether every dependent type as in \autoref{def:resolution-conditions} is generated by instances of NIP formulae. We also do not know if every co-distal one is generated by instances of weak semi-equations.
\end{remark}

\section{Adding structure on a named set}\label{sec:specialized-tameness}

Recall the notion of enrichment of a structure from \autoref{sec:intro}. In this section we want to apply the criteria from the previous section to theories that arise from such enrichments.

So suppose \(\smallstruc\) is an \(\smalllang\)-structure with infinite universe \(\smalldomain\), \(\namedsetlang\) is a relational language disjoint from \(\smalllang\), and \(\namedsetstruc\) is an \(\namedsetlang\)-structure whose universe is an infinite subset of \(\smalldomain\). Let \(\fullstruc \coloneqq \smallstruc[\namedsetstruc]\).

We let \(\smalltheory\coloneqq \theory{\smallstruc}\), \(\namedsettheory\coloneqq \theory{\namedsetstruc}\), and \(\fulltheory\coloneqq \theory{\fullstruc}\) with language \(\fulllang\). We work in a monster \(\fullmonster\succcurlyeq\fullstruc\) of \(\fulltheory\), and let \(\namedset\) denote its named set.

For every \(\struc \preccurlyeq \fullmonster\), we write \(\namedsetstruc^{\struc}\) for the \(\namedsetlang\)-structure on \(\namedset(\struc)\). In particular, \(\namedsetstruc^{\fullmonster}\) is a monster of \(\namedsettheory\), so, by types etc.\ in \(\namedsettheory\), we mean in \(\namedsetstruc^{\fullmonster}\).

\subsection{Pure stable embeddedness}\label{subsec:pure-stable-embeddedness}

\begin{definition}[Pure stable embeddedness, cf.\ Corollary~5.8 in \cite{PynnCoates2024TamePairs}]\label{def:pse}
    We say that \(\namedset\) is \emph{purely stably embedded} in \(\fulltheory\) as an \(\namedsetlang\)-structure, or that \(\pse{\namedsettheory}\) holds, if, for every \(n<\omega\), every subset of \(\namedset^n\) definable in \(\fullmonster\) with parameters is definable in \(\namedsetstruc^{\fullmonster}\) with parameters from \(\namedset\).
\end{definition}

\begin{restatable}[Pure stable embeddedness and the induced structure]{lemma}{pseandinducedstructure}\label{lem:pse}
    The following are equivalent:
    \begin{itemize}
        \item \(\pse{\namedsettheory}\) holds.
        \item For every small \(\struc\preccurlyeq\fullmonster\) and every \(n<\omega\), every \(\domain\)-definable subset of \(\namedset^n\) is definable in \(\namedsetstruc^{\fullmonster}\) over \(\namedset(\struc)\).
        \item For every small \(\struc\preccurlyeq\fullmonster\), every \(n<\omega\), and every \(\bar b\in\namedset^n\), we have \(\tp{\bar b}{\namedset(\struc)}{\namedsettheory}\vdash\tp{\bar b}{\domain}{\fulltheory}\).
        \item \(\namedset\) is stably embedded in \(\fulltheory\), and \(\indstruc{\namedset(\fullstruc)}{\fullstruc}\) and \(\namedsetstruc\) are interdefinable with parameters.
    \end{itemize}
    If \(\pse{\namedsettheory}\) holds, then \(\indstruc{\namedset}{\fulltheory}(\namedset(\struc))\) and \(\namedsetstruc^{\fullmonster}(\namedset(\struc))\) are interdefinable for every small \(\struc\preccurlyeq\fullmonster\).
\end{restatable}

\begin{proof}
    Let \(\struc\preccurlyeq\fullmonster\) be small, put \(A\coloneqq\namedset(\struc)\), and let \(X\subseteq\namedset^n\) be defined by \(\varphi(\bar x,\bar m)\) with \(\bar m\) from \(\domain\). Assume \(\pse{\namedsettheory}\) and choose an \(\namedsetlang\)-formula \(\psi(\bar x,\bar z)\) and a tuple \(\bar q\) from \(\namedset\) such that \(\psi(\bar x,\bar q)\) defines \(X\) in \(\namedsetstruc^{\fullmonster}\). The existence of such a tuple \(\bar q\) is expressible over \(\domain\), so, by elementarity, we may take it from \(A\). Conversely, the second item gives \(\pse{\namedsettheory}\) by taking a small elementary submodel containing the parameters defining a given subset of \(\namedset^n\).

    Clearly, the second item implies the third. Conversely, by the third item, two tuples in \(\namedset^n\) agreeing on all \(\namedsetlang(A)\)-formulae cannot disagree on \(\varphi(\bar x,\bar m)\). By compactness, there are finitely many \(\namedsetlang(A)\)-formulae for which this already holds. The disjunction of the truth patterns on these formulae realized in \(X\) defines \(X\) over \(A\) in \(\namedsetstruc^{\fullmonster}\).

    Assume \(\pse{\namedsettheory}\). Then \(\namedset\) is stably embedded in \(\fulltheory\). Every basic relation of \(\indstruc{\namedset}{\fulltheory}\) is the restriction of an \(\emptyset\)-definable \(\fulltheory\)-relation, so the second item gives a definition over \(A\) in \(\namedsetstruc^{\fullmonster}\). Conversely, every basic relation of \(\namedsetstruc^{\fullmonster}\) is \(\emptyset\)-definable in \(\indstruc{\namedset}{\fulltheory}\). This proves the last assertion and, taking \(\struc=\fullstruc\) and restricting the definitions to \(\namedset(\fullstruc)\), the fourth item.

    Now assume the fourth item. By elementarity, the definitions of the basic relations of \(\indstruc{\namedset(\fullstruc)}{\fullstruc}\) in \(\namedsetstruc\) give definitions of the corresponding relations of \(\indstruc{\namedset}{\fulltheory}\) in \(\namedsetstruc^{\fullmonster}\). By stable embeddedness, \(X\) is definable with parameters from \(\namedset\) in \(\fullmonster\), hence in \(\indstruc{\namedset}{\fulltheory}\), and thus in \(\namedsetstruc^{\fullmonster}\).
\end{proof}

Note that in the third item of \autoref{lem:pse} it suffices to consider models of size at most \(\sizeof{\fulltheory}+\aleph_0\). Indeed, given a formula over \(\domain\), we can take an elementary submodel of \(\struc\) of this size containing its parameters. Tuples with the same \(\namedsettheory\)-type over \(\namedset(\struc)\) still have the same type over the intersection of the smaller model with \(\namedset\).

\begin{restatable}[Tameness of enrichments]{corollary}{specializedtamenesscriteria}\label{cor:specialized-nip-criterion}\label{cor:specialized-distality-criterion}
    Assume \(\pse{\namedsettheory}\). Then the following hold:
    \begin{enumerate}
        \item \(\fulltheory\) is NIP if and only if \(\namedsettheory\) is NIP and \(\resnip\) holds.
        \item \(\fulltheory\) is distal if and only if \(\namedsettheory\) is distal and \(\resdist\) holds.
    \end{enumerate}
\end{restatable}

\begin{proof}
    By \autoref{lem:pse} and \autoref{fact:basic-tameness-preservation}, \(\namedsettheory\) is NIP, respectively distal, if and only if the induced structure \(\indstruc{\namedset}{\fulltheory}\) is. If \(\fulltheory\) is NIP, respectively distal, then its induced structure has the same property, and \autoref{prop:nip-criterion} and \autoref{prop:distality-criterion} give the respective resolution conditions.

    Conversely, suppose \(\namedsettheory\) is NIP and \(\resnip\) holds. Since \(\namedset\) is stably embedded and its induced structure is NIP, \(\namedset\) is dependent by \autoref{fact:stably-embedded-dependent}. Now \autoref{prop:nip-criterion} gives that \(\fulltheory\) is NIP.

    If \(\namedsettheory\) is distal and \(\resdist\) holds, the first item gives that \(\fulltheory\) is NIP, since \(\resdist\) implies \(\resnip\). As \(\indstruc{\namedset}{\fulltheory}\) is distal, \autoref{lem:distal-set-induced} now gives that \(\namedset\) is co-distal in \(\fulltheory\). Then we apply \autoref{prop:distality-criterion} to get what we want.
\end{proof}

\subsection{A method for proving pure stable embeddedness and resolution}\label{subsec:proving-pse-and-res}

In this subsection, we give sufficient criteria for \(\pse{\namedsettheory}\) and \(\resol{\smalltheory}\) holding in \(\fullstruc\). We start with the following piece of terminology:

\begin{restatable}[Homogeneous set]{definition}{homogeneoussetdef}\label{def:homogenous-set}
    Let \(\struc\) be a structure. A set \(X \subseteq \domain^\sizeof{\bar x}\) is called \emph{homogeneous} (in \(\struc\)) for an \(\lang{\struc}(\bar b)\)-formula \(\varphi(\bar x;\bar b)\) if either
    \[
    X \subseteq \varphi(\struc;\bar b) \quad \textnormal{ or } \quad X \cap \varphi(\struc;\bar b) = \emptyset.
    \]
    For \(B \subseteq \domain^\sizeof{\bar y}\), we say \(X\) is \emph{\(B\)-homogeneous} for \(\varphi(\bar x;\bar y)\) if it is homogeneous for every \(\varphi(\bar x;\bar b)\) (\(\bar b \in B\)).
\end{restatable}

We prove

\begin{restatable}[Stable embeddedness and resolution from homogeneous sets]{proposition}{homogeneoussetscriterion}\label{prop:homogeneous-sets-criterion}
    Put \(\namedsetstruc^+\coloneqq(\namedsetstruc,\indstruc{\namedset(\fullstruc)}{\smallstruc})\). Suppose that, for every \(\smalllang\)-formula \(\varphi(\bar x;\bar y)\), there are finitely many \(\smalllang\)-formulae \(\delta_i(\bar x;\bar z_i)\) such that each \(\bar a\in\smalldomain^\sizeof{\bar x}\) belongs to a \(\namedset(\fullstruc)^\sizeof{\bar y}\)-homogeneous set \(\delta_i(\smallstruc;\bar q)\) for \(\varphi(\bar x;\bar y)\), with \(\bar q\in\namedset(\fullstruc)^\sizeof{\bar z_i}\). Then \(\namedset\) is stably embedded in \(\fulltheory\), and \(\indstruc{\namedset(\fullstruc)}{\fullstruc}\) and \(\namedsetstruc^+\) are interdefinable without parameters.
    
    If, in addition, \(\namedset(\fullstruc)\) is well-ordered by an \(\emptyset\)-definable relation in \(\namedsetstruc^+\), then \(\resol{\smalltheory}\) holds.
\end{restatable}

\begin{restatable}[Pure stable embeddedness from homogeneous sets]{corollary}{psefromhomogeneoussets}\label{cor:pse-from-homogeneous-sets}
    Suppose that, for every \(\smalllang\)-formula \(\varphi(\bar x;\bar y)\), there are finitely many \(\smalllang\)-formulae \(\delta_i(\bar x;\bar z_i)\) such that each \(\bar a\in\smalldomain^\sizeof{\bar x}\) belongs to a \(\namedset(\fullstruc)^\sizeof{\bar y}\)-homogeneous set \(\delta_i(\smallstruc;\bar q)\) for \(\varphi(\bar x;\bar y)\), with \(\bar q\in\namedset(\fullstruc)^\sizeof{\bar z_i}\). Then the following are equivalent:
    \begin{itemize}
        \item \(\pse{\namedsettheory}\);
        \item every relation of \(\indstruc{\namedset(\fullstruc)}{\smallstruc}\) is definable in \(\namedsetstruc\) with parameters.
    \end{itemize}
\end{restatable}

\begin{proof}
    By \autoref{prop:homogeneous-sets-criterion} and the fourth item of \autoref{lem:pse}, \(\pse{\namedsettheory}\) holds if and only if \(\namedsetstruc^+\) and \(\namedsetstruc\) are interdefinable with parameters, which is exactly the second item.
\end{proof}

We make the following observations:

\begin{restatable}[Definability of homogeneity]{observation}{homogeneityistraceexpressible}\label{obs:homogeneity-trace-expressible}
    For \(\smalllang\)-formulae \(\delta(\bar x;\bar z)\) and \(\varphi(\bar x;\bar y)\) and \(\bar q \in \namedset^\sizeof{\bar z}\), the statement ``\(\delta(\fullmonster;\bar q)\) is \(\namedset^\sizeof{\bar y}\)-homogeneous for \(\varphi(\bar x;\bar y)\)'' is expressible by the \(\fulllang\)-formula
    \[
    \forall \bar y \in \namedset^\sizeof{\bar y}\neg \exists \bar x_1,\bar x_2: \delta(\bar x_1;\bar q) \land \delta(\bar x_2;\bar q) \land \varphi(\bar x_1;\bar y) \land \neg\varphi(\bar x_2;\bar y).
    \]
    If \(\namedsetstruc \expands \indstruc{\namedset(\fullstruc)}{\smallstruc}\), then this formula is equivalent to an \(\namedsetlang(\bar q)\)-formula.
\end{restatable}

\begin{restatable}[Set membership and homogeneity of sets]{observation}{setmembershipandhomogeneity}\label{obs:set-membership-homogeneity}
    Suppose \(\delta(\bar x;\bar z)\) and \(\varphi(\bar x;\bar y)\) are \(\smalllang\)-formulae, \(\bar q \in \namedset^\sizeof{\bar z}\), \(\delta(\fullmonster;\bar q)\) is \(\namedset^\sizeof{\bar y}\)-homogeneous for \(\varphi(\bar x;\bar y)\) and \(\bar a \in \delta(\fullmonster;\bar q)\). Then, for all \(\bar b \in \namedset^\sizeof{\bar y}\),
    \[
    \bar a \in \varphi(\fullmonster;\bar b) \iff \exists \bar x: \delta(\bar x;\bar q) \land \varphi(\bar x;\bar b).
    \]
    If \(\namedsetstruc \expands \indstruc{\namedset(\fullstruc)}{\smallstruc}\), then the latter is equivalent to an \(\namedsetlang(\bar q\bar b)\)-formula.
\end{restatable}

We prove \autoref{prop:homogeneous-sets-criterion} by a back-and-forth argument on the following class of maps:

\begin{restatable}[Good sets and maps]{definition}{goodsetsandmaps}\label{def:good-sets-and-maps}
    A small set \(D\subseteq\fullmonster\) is called \emph{good} if, for every finite tuple \(\bar d\) from \(D\) and every \(\smalllang\)-formula \(\varphi(\bar x;\bar y)\) with \(\sizeof{\bar x}=\sizeof{\bar d}\), there are an \(\smalllang\)-formula \(\delta(\bar x;\bar z)\) and \(\bar q\in (D\cap\namedset)^\sizeof{\bar z}\) such that \(\bar d\in\delta(\fullmonster;\bar q)\) and \(\delta(\fullmonster;\bar q)\) is \(\namedset^\sizeof{\bar y}\)-homogeneous for \(\varphi(\bar x;\bar y)\).

    An \(\smalllang\)-partial elementary map \(f:D\to\fullmonster\) is called \emph{good} if \(D\) is good, \(f(D\cap\namedset)\subseteq\namedset\), and \(f\res(D\cap\namedset)\) is \(\namedsetlang\)-partial elementary.
\end{restatable}

\begin{restatable}[Extending good maps]{lemma}{goodmapextension}\label{lem:good-map-extension}
    Assume \(\namedsetstruc \expands \indstruc{\namedset(\fullstruc)}{\smallstruc}\). Let \(f:D\to\fullmonster\) be good. Then \(f(D)\) and \(f^{-1}:f(D)\to D\) are good, and
    \[
        f(D)\cap\namedset=f(D\cap\namedset).
    \]
    If \(D\cap\namedset\subseteq H\subseteq\namedset\) is small and \(e:H\to\namedset\) is \(\namedsetlang\)-partial elementary extending \(f\res(D\cap\namedset)\), then \(f\cup e\) is good.
\end{restatable}

\begin{proof}
    Let \(d\in D\setminus\namedset\). Apply goodness of \(D\) to \(x=y\), obtaining a set \(\delta(\fullmonster;\bar q)\) containing \(d\) and homogeneous for every \(x=q\) with \(q\in\namedset\). This set misses \(\namedset\). Its disjointness from \(\namedset\) is expressible by an \(\namedsetlang(\bar q)\)-formula. Hence \(\delta(\fullmonster;f(\bar q))\) also misses \(\namedset\), and it contains \(f(d)\) by \(\smalllang\)-elementarity. Thus \(f(D)\cap\namedset=f(D\cap\namedset)\).

    For any homogeneous set witnessing goodness at a tuple from \(D\), membership is preserved by \(\smalllang\)-elementarity and homogeneity by \autoref{obs:homogeneity-trace-expressible} and \(\namedsetlang\)-elementarity. This proves that \(f(D)\) is good. The equality just proved then makes \(f^{-1}\) good as well.

    Now let \(H\) and \(e\) be as in the statement. The maps agree on \(D\cap H=D\cap\namedset\), and their union is injective since \(f(D\setminus\namedset)\) misses \(\namedset\). Given a \(\smalllang\)-formula \(\varphi(\bar x;\bar y)\), a tuple \(\bar d\) from \(D\), and \(\bar h\) from \(H\), choose a homogeneous set \(\delta(\fullmonster;\bar q)\) containing \(\bar d\) with \(\bar q\) from \(D\cap\namedset\). By \autoref{obs:set-membership-homogeneity},
    \[
        \varphi(\bar d;\bar h)\quad\Longleftrightarrow\quad
        \exists\bar x\,\bigl(\delta(\bar x;\bar q)\land\varphi(\bar x;\bar h)\bigr).
    \]
    The right-hand side is expressible in \(\namedsetstruc^{\fullmonster}\) and is preserved by \(e\). Applying the same observation to \(f(\bar d)\) and \(f(\bar q)=e(\bar q)\) gives
    \[
    \varphi(\bar d;\bar h) \iff \varphi(f(\bar d);e(\bar h)).
    \]
    Thus \(f\cup e\) is \(L_0\)-partial elementary.

    To see that \(D\cup H\) is good, write a tuple from it, after reordering, as \(\bar d\bar h\) with \(\bar d\) from \(D\) and \(\bar h\) from \(H\), and take a \(\smalllang\)-formula \(\psi(\bar x,\bar u;\bar y)\). Apply goodness of \(D\) to \(\psi(\bar x;\bar u,\bar y)\), obtaining \(\delta(\bar x;\bar q)\). Then
    \[
        \delta(\bar x;\bar q)\land\bar u=\bar h
    \]
    defines the required homogeneous set around \(\bar d\bar h\), with parameters from \(H=(D\cup H)\cap\namedset\). Finally, the restriction of \(f\cup e\) to \(H\) is \(e\), so \(f\cup e\) is good.
\end{proof}

\begin{proof}[Proof of \autoref{prop:homogeneous-sets-criterion}]
    Since \(\smallstruc[\namedsetstruc^+]\) is a definitional expansion of \(\fullstruc\), we may replace \(\namedsetstruc\) by \(\namedsetstruc^+\) and thus assume that \(\namedsetstruc \expands \indstruc{\namedset(\fullstruc)}{\smallstruc}\).

    For each \(\varphi\) and its finite list \(\delta_i\), the hypothesis is first-order expressible (see \autoref{obs:homogeneity-trace-expressible}), so it holds in every model of \(\fulltheory\). In particular, every small elementary submodel of \(\fullmonster\) has good universe.

    We show that every good map is \(\fulllang\)-partial elementary -- without loss, we may assume that \(\fulllang\) is relational. Therefore, good maps preserve all atomic formulae.

    Let \(f:D\to\fullmonster\) be good and let \(a\in\fullmonster\). Choose a small \(\struc\preccurlyeq\fullmonster\) with universe \(\domain\) containing \(D\cup\{a\}\). By saturation of \(\namedsetstruc^{\fullmonster}\), extend \(f\res(D\cap\namedset)\) to an \(\namedsetlang\)-partial elementary map \(e:\namedset(\struc)\to\namedset\). By \autoref{lem:good-map-extension}, \(f\cup e\) is good. By saturation of the \(\smalllang\)-reduct, choose \(a'\) such that
    \[
        g\coloneqq f\cup e\cup\{(a,a')\}
    \]
    is \(\smalllang\)-partial elementary. Its domain \(D\cup\namedset(\struc)\cup\{a\}\) is contained in \(\domain\) and contains \(\namedset(\struc)\). Therefore, it is good, and \(g\) is good since its restriction to \(\namedset(\struc)\) is \(e\). Inverses of good maps are good by \autoref{lem:good-map-extension}, so this also gives the back step. Induction on formulae now shows that every good map is \(\fulllang\)-partial elementary.

    Let \(\struc\preccurlyeq\fullmonster\) be small and let \(\bar q,\bar q'\) from \(\namedset\) have the same \(\namedsettheory\)-type over \(\namedset(\struc)\). The identity on \(\domain\) is good. Apply \autoref{lem:good-map-extension} to the \(\namedsetlang\)-partial elementary map fixing \(\namedset(\struc)\) and sending \(\bar q\) to \(\bar q'\). The resulting map is good, hence \(\fulllang\)-partial elementary. By \autoref{lem:pse}, \(\pse{\namedsettheory}\) holds. In particular, \(\namedset\) is stably embedded in \(\fulltheory\).

    The empty map is also good, since for the empty tuple we may take \(\delta=\top\). So, by the same argument, for every finite tuple \(\bar q\) from \(\namedset\),
    \[
        \tp{\bar q}{\emptyset}{\namedsettheory}\vdash\tp{\bar q}{\emptyset}{\fulltheory}.
    \]
    By compactness as in the proof of \autoref{lem:pse}, every basic relation of \(\indstruc{\namedset}{\fulltheory}\) is therefore \(\emptyset\)-definable in \(\namedsetstruc^{\fullmonster}\). The converse holds by definition. By elementarity, \(\indstruc{\namedset(\fullstruc)}{\fullstruc}\) and \(\namedsetstruc\) are interdefinable.

    Assume now that \(\namedset(\fullstruc)\) is well-ordered by an \(\emptyset\)-definable relation in \(\namedsetstruc\), and let \(b/\domain\) be resolved. Put \(D\coloneqq\domain\cup\{b\}\), so \(D\cap\namedset=\namedset(\struc)\). Fix a tuple \(\bar d\) from \(D\) and a \(\smalllang\)-formula \(\varphi(\bar x;\bar y)\). Choose \(i\) for which there is a tuple \(\bar q\) witnessing \(\bar d\in\delta_i(\fullmonster;\bar q)\) and the required homogeneity. For this fixed \(i\), the assertion that, whenever such witnesses exist, there is a lexicographically least one is first-order and holds in the original structure. It therefore holds in \(\fullmonster\). Choose this least \(\bar q\). It is uniquely definable over \(\bar d\), so its coordinates lie in
    \[
        \acl{\domain b}\cap\namedset=\namedset(\struc).
    \]
    Hence \(D\) is good. If \(b'\equiv^{\smalltheory}_{\domain}b\), the map fixing \(\domain\) and sending \(b\) to \(b'\) is good, hence \(\fulllang\)-partial elementary. This proves \(\resol{\smalltheory}\).
\end{proof}

We prove one more lemma that helps us later to verify the hypotheses of \autoref{prop:homogeneous-sets-criterion}. For that, we also need another fact and one more form of stable embeddedness.

\begin{fact}[Uniform definability of types over finite sets, \cite{ChernikovSimon2015ExternallyDefinableII}, Corollary~6.17 in \cite{Simon2015GuideNIP}]\label{fact:finite-base-traces}
    Suppose that \(\smalltheory\) is NIP. For each \(\smalllang\)-formula \(\varphi(\bar x;\bar y)\) there are finitely many \(\smalllang\)-formulae \(\delta_i(\bar x;\bar z_1,\ldots,\bar z_{k_i})\), with \(\sizeof{\bar z_j}=\sizeof{\bar x}\), such that the following holds: given a finite nonempty set \(F\) of \(\bar x\)-tuples in a model of \(\smalltheory\) and a parameter tuple \(\bar b\) from the model, some \(i\) and some \(\bar c_1,\ldots,\bar c_{k_i}\in F\) satisfy
    \[
        \varphi(\bar u;\bar b)\quad\Longleftrightarrow\quad
        \delta_i(\bar u;\bar c_1,\ldots,\bar c_{k_i})
        \qquad(\bar u\in F).
    \]
\end{fact}

We call \(\namedsetstruc\) \emph{uniformly stably embedded} in the monster \(\namedsetstruc^{\fullmonster}\) of its theory if, for every \(\namedsetlang\)-formula \(\eta(\bar x;\bar z)\), there are finitely many \(\namedsetlang\)-formulae \(\{\delta_1(\bar x;\bar y_1),...,\delta_\ell(\bar x;\bar y_\ell)\}\), depending only on \(\eta\), such that, for every tuple \(\bar c\) of length \(\sizeof{\bar z}\) from \(\namedset\), there are \(i \in \{1,...,\ell\}\) and \(\bar q \in \namedset(\fullstruc)^\sizeof{\bar y_i}\) such that \(\eta(\namedsetstruc^{\fullmonster};\bar c) \cap \namedset(\fullstruc)^\sizeof{\bar x} = \delta_i(\namedsetstruc;\bar q)\).

\begin{restatable}[Uniform definitions of base relations on \(\namedset\)]{lemma}{tracesofbaseformulae}\label{lem:uniform-base-traces}
    Assume \(\namedsetstruc \expands \indstruc{\namedset(\fullstruc)}{\smallstruc}\). Suppose that \(\smalltheory\) is NIP and that \(\namedsetstruc\) is uniformly stably embedded in \(\namedsetstruc^{\fullmonster}\). For every \(\smalllang\)-formula \(\varphi(\bar x;\bar y)\), there are finitely many \(\namedsetlang\)-formulae \(\rho_j(\bar x;\bar z_j)\) with the following property: for every small \(\struc\preccurlyeq\fullmonster\) and every \(\bar b\in\domain^{\sizeof{\bar y}}\), there are an index \(j\) and a tuple \(\bar q\in\namedset(\struc)^{\sizeof{\bar z_j}}\) such that
    \[
        \fullmonster\models
        \forall\bar x\in\namedset^{\sizeof{\bar x}}\,
        \bigl(\varphi(\bar x;\bar b)\leftrightarrow\rho_j(\bar x;\bar q)\bigr).
    \]
\end{restatable}

\begin{proof}
    Fix \(\varphi(\bar x;\bar y)\) and take the finite list \(\delta_i\) from \autoref{fact:finite-base-traces}. The restriction of each \(\delta_i\), with all its variables ranging over \(\namedset(\fullstruc)\), is definable in \(\namedsetstruc\) by an \(\namedsetlang\)-formula
    \(\eta_i(\bar x;\bar z_1,\ldots,\bar z_{k_i})\).

    Fix \(\bar b\in\smalldomain^{\sizeof{\bar y}}\) and put
    \[
        X\coloneqq
        \{\bar a\in\namedset(\fullstruc)^{\sizeof{\bar x}}:
        \smallstruc\models\varphi(\bar a;\bar b)\}.
    \]
    On every finite set \(F\subseteq\namedset(\fullstruc)^{\sizeof{\bar x}}\), some instance of one of the \(\eta_i\), with parameters from \(\namedset(\fullstruc)\), agrees with \(X\). There is an index \(i\) such that every finite \(F\) admits such an instance of \(\eta_i\). Otherwise, for each \(i\), choose a finite set \(F_i\) on which no instance of \(\eta_i\) over \(\namedset(\fullstruc)\) agrees with \(X\). Their union contradicts \autoref{fact:finite-base-traces}.

    By compactness and saturation, some instance of this \(\eta_i\) in \(\namedsetstruc^{\fullmonster}\) agrees with \(X\) on all of \(\namedset(\fullstruc)^{\sizeof{\bar x}}\). Uniform stable embeddedness gives a definition of \(X\) in \(\namedsetstruc\) with parameters from \(\namedset(\fullstruc)\), using a formula depending only on \(\eta_i\). Since there are only finitely many \(i\), this gives a finite list \(\rho_j(\bar x;\bar z_j)\), depending only on \(\varphi\).

    Since \(\bar b\) was arbitrary, the original combined structure satisfies
    \[
        \forall\bar y\ \bigvee_j
        (\exists\bar z_j\in\namedset^{\sizeof{\bar z_j}})\,
        \forall\bar x\in\namedset^{\sizeof{\bar x}}\,
        \bigl(\varphi(\bar x;\bar y)\leftrightarrow
        \rho_j(\bar x;\bar z_j)\bigr),
    \]
    where each \(\rho_j\) is interpreted in \(\namedsetstruc\). This sentence therefore belongs to \(\fulltheory\).

    Now let \(\struc\preccurlyeq\fullmonster\) be small and let \(\bar b\in\domain^{\sizeof{\bar y}}\). Applying this sentence in \(\struc\) gives an index \(j\) and a tuple \(\bar q\in\namedset(\struc)^{\sizeof{\bar z_j}}\). By elementarity, the resulting equivalence holds on all of \(\namedset^{\sizeof{\bar x}}\) in \(\fullmonster\), as required.
\end{proof}

\section{Enrichment of a theory and strong determination}\label{sec:enrichment}

Let \(\pairsupertheory\) be a complete theory and \(\namedset\) an \(\emptyset\)-definable set. Given an expansion \(\namedsetstruc\) of \(\indstruc{\namedset}{\pairsupertheory}\) in a language \(\namedsetlang\), we write \(\fulltheory \coloneqq \pairsupertheory[\namedsetstruc]\) for the theory whose models satisfy \(\pairsupertheory\) and induce a model of \(\namedsettheory \coloneqq \theory{\namedsetstruc}\) on \(\namedset\). I.e.\ we get \(\fulltheory\) by adding to \(\pairsupertheory\) all the axioms of \(\namedsettheory\) relativized to \(\namedset\), making all added relations false outside of \(\namedset\), and taking for the induced relations fresh symbols and identifying them with their \(\pairsupertheory\)-definitions on \(\namedset\) (cf.\ \cite{ConantDElbeeHaleviJimenezRideauKikuchi2025Enriching}).

Recall the definition of stable embeddedness. We have the following well-known results:

\begin{fact}[Proposition 2.7 in \cite{ConantDElbeeHaleviJimenezRideauKikuchi2025Enriching}]\label{fact:induced-structure-after-enrichment}
    If \(\namedset\) is \(\emptyset\)-definable and stably embedded in \(\pairsupertheory\), and \(\namedsetstruc\) expands its induced structure, then \(\pairsupertheory[\namedsetstruc]\) is complete. In this theory \(\namedset\) is stably embedded and its induced structure is interdefinable without parameters with \(\namedsetstruc\).
\end{fact}

\begin{fact}[Fact~3.6 in \cite{ConantDElbeeHaleviJimenezRideauKikuchi2025Enriching}]\label{fact:nip-preservation-enrichment}
    Let \(\pairsupertheory\) be a complete NIP \(\pairsuperlang\)-theory, let \(\namedset\) be an \(\emptyset\)-definable stably embedded set in \(\pairsupertheory\), and let \(\namedsetstruc\) be a structure with universe \(\namedset\) expanding \(\indstruc{\namedset}{\pairsupertheory}\), in a relational language \(\namedsetlang\) disjoint from \(\pairsuperlang\). Let \(\fulltheory\coloneqq\pairsupertheory[\namedsetstruc]\). Then \(\theory{\namedsetstruc}\) is NIP if and only if \(\fulltheory\) is NIP.
\end{fact}

Recall \autoref{def:resolution-conditions}. We prove

\begin{restatable}[Enrichment under resolution]{theorem}{enrichmentunderresolution}\label{thm:enrichment-under-resolution}
    Let \(\pairsupertheory\) be a complete \(\pairsuperlang\)-theory, let \(\namedset\) be an \(\emptyset\)-definable stably embedded set in \(\pairsupertheory\), and let \(\namedsetstruc\) expand \(\indstruc{\namedset}{\pairsupertheory}\) in a relational language \(\namedsetlang\) disjoint from \(\pairsuperlang\). Put \(\fulllang\coloneqq\pairsuperlang\cup\namedsetlang\) and \(\fulltheory\coloneqq\pairsupertheory[\namedsetstruc]\). Then:
    \begin{enumerate}
        \item If \(\resnip\) holds in \(\pairsupertheory\) w.r.t.\ \(\namedset\), then \(\fulltheory\) is NIP if and only if \(\theory{\namedsetstruc}\) is NIP.
        \item If \(\resdist\) holds in \(\pairsupertheory\) w.r.t.\ \(\namedset\), then \(\fulltheory\) is distal if and only if \(\theory{\namedsetstruc}\) is distal.
    \end{enumerate}
\end{restatable}

\begin{restatable}{corollary}{distalitypreservationenrichment}\label{thm:distality-preservation-enrichment}
     Let \(\pairsupertheory\) be a complete distal \(\pairsuperlang\)-theory, let \(\namedset\) be an \(\emptyset\)-definable stably embedded set in \(\pairsupertheory\), and let \(\namedsetstruc\) be a structure with universe \(\namedset\) expanding \(\indstruc{\namedset}{\pairsupertheory}\), in a relational language \(\namedsetlang\) disjoint from \(\pairsuperlang\). Let \(\fulltheory\coloneqq\pairsupertheory[\namedsetstruc]\). Then \(\theory{\namedsetstruc}\) is distal if and only if \(\fulltheory\) is distal.
\end{restatable}

\begin{proof}
    If \(\pairsupertheory\) is distal, then \(\resdist\) holds in \(\pairsupertheory\) by \autoref{prop:distality-criterion}. Apply \autoref{thm:enrichment-under-resolution}.
\end{proof}

For the proof of \autoref{thm:enrichment-under-resolution} we use the following results from \cite{ConantDElbeeHaleviJimenezRideauKikuchi2025Enriching}. We write \(\namedset^{eq}(\struc)\) for the union of the quotients of finite powers of \(\namedset(\struc)\) by \(\emptyset\)-definable equivalence relations in \(\pairsuperlang\).

\begin{fact}[Lemma~2.5(a) and Proposition~2.8(c) in \cite{ConantDElbeeHaleviJimenezRideauKikuchi2025Enriching}]\label{fact:enrichment-type-decomposition}
    Let \(\struc\) be a structure with universe \(\domain\), let \(B\subseteq\domain\) and let \(\bar a\) be a tuple from \(\domain\).
    \begin{enumerate}
        \item If \(\struc\models\pairsupertheory\) and \(\bar a\) is finite, then there is a tuple \(\bar d\) from \(\namedset(\struc)\) of length at most \(\sizeof{B}+\sizeof{\pairsupertheory}\) such that, for every \(\mathcal N\succcurlyeq\struc\),
        \[
            \tp{\bar a}{B\bar d}{\pairsupertheory}
            \ \vdash\
            \tp{\bar a}{B\namedset(\mathcal N)}{\pairsupertheory}.
        \]
        \item Suppose that \(\struc\models\fulltheory\) and that \(\bar c\) is a tuple from \(\namedset^{eq}(\struc)\) such that
        \[
            \tp{\bar a}{B\bar c}{\pairsupertheory^{eq}}
            \ \vdash\
            \tp{\bar a}{B\namedset(\mathcal N)}{\pairsupertheory}
        \]
        for some saturated \(\mathcal N\succcurlyeq\struc\) of size greater than \(\sizeof{B}\). If \(B=\emptyset\) or \(B\) is the universe of an elementary submodel of \(\struc\), then
        \[
            \tp{\bar a\bar c}{B}{\pairsupertheory^{eq}}
            \ \cup\
            \tp{\bar c}{\namedset(B)}{\namedsettheory^{eq}}
            \ \vdash\
            \tp{\bar a\bar c}{B}{\fulltheory^{eq}}.
        \]
    \end{enumerate}
\end{fact}

We work in \(\fullmonster\) and use the following consequence.

\begin{lemma}[Decomposition lemma]\label{lem:enrichment-decomposition}
    Every \(\fulllang\)-formula \(\varphi(\bar x)\) is equivalent modulo \(\fulltheory\) to a finite disjunction of formulae of the form
    \[
        (\exists\bar z\in\namedset^\sizeof{\bar z})\,
        \bigl(\alpha(\bar x,\bar z)\wedge\beta(\bar z)\bigr),
    \]
    where \(\alpha\) is an \(\pairsuperlang\)-formula and \(\beta\) is an \(\namedsetlang\)-formula with quantifiers relativized to \(\namedset\).
\end{lemma}

\begin{proof}
    Suppose \(\varphi(\bar a)\) holds and take a small \(\struc\preccurlyeq\fullmonster\) containing \(\bar a\). Apply the first item of \autoref{fact:enrichment-type-decomposition} to \(\struc\res\pairsuperlang\) with \(B=\emptyset\), obtaining \(\bar c\). By the second item with \(\mathcal N=\fullmonster\), we get
    \[
        \tp{\bar a\bar c}{\emptyset}{\pairsupertheory}
        \ \cup\
        \tp{\bar c}{\emptyset}{\namedsettheory}
        \ \vdash\
        \tp{\bar a\bar c}{\emptyset}{\fulltheory}.
    \]
    By compactness, finitely many formulae from the two types on the left already imply \(\varphi(\bar x)\). Let \(\bar q\) be the finite subtuple of \(\bar c\) used in these formulae and let \(\alpha(\bar x,\bar z)\) and \(\beta(\bar z)\) be the respective conjunctions. Then \(\alpha(\bar a,\bar q)\) and \(\beta(\bar q)\) hold. Thus we get a formula of the required form which holds of \(\bar a\) and implies \(\varphi(\bar x)\).

    Since \(\bar a\) was arbitrary, a second application of compactness gives that \(\varphi(\bar x)\) implies a finite disjunction of such formulae.
\end{proof}

\begin{proof}[Proof of \autoref{thm:enrichment-under-resolution}]
    By \autoref{fact:induced-structure-after-enrichment}, the induced structure on \(\namedset\) in \(\fulltheory\) is interdefinable with \(\namedsetstruc^{\fullmonster}\). Thus, if \(\fulltheory\) is NIP, respectively distal, then so is \(\namedsettheory\), by \autoref{fact:basic-tameness-preservation}.

    Suppose that \(\resnip\) holds in \(\pairsupertheory\) and that \(\namedsettheory\) is NIP. The structure \(\indstruc{\namedset}{\pairsupertheory}\) is a reduct of \(\namedsetstruc^{\fullmonster}\), hence NIP. Since \(\namedset\) is stably embedded in \(\pairsupertheory\), it is dependent there by \autoref{fact:stably-embedded-dependent}. By \autoref{prop:nip-criterion}, \(\pairsupertheory\) is NIP. Now \autoref{fact:nip-preservation-enrichment} gives that \(\fulltheory\) is NIP.

    Suppose that \(\resdist\) holds in \(\pairsupertheory\) and that \(\namedsettheory\) is distal. Since \(\resdist\) implies \(\resnip\), the preceding paragraph gives that \(\fulltheory\) is NIP. Suppose towards a contradiction that \(\fulltheory\) is not distal. By \autoref{lem:distal-witness}, take an indiscernible sequence \((\bar a_i)_{i\in\Q}\) of finite tuples, a singleton \(b\), and an \(\fulllang\)-formula \(\varphi(\bar x;y)\) such that the punctured sequence is indiscernible over \(b\) and \(\varphi(\bar a_i;b)\) holds if and only if \(i\neq0\).

    Apply \autoref{lem:enrichment-decomposition} to \(\varphi(\bar x;y)\). Since \(\varphi(\bar a_1;b)\) holds, we can choose a disjunct
    \[
        (\exists\bar z\in\namedset^\sizeof{\bar z})\,
        \bigl(\alpha(\bar x,\bar z;y)\wedge\beta(\bar z)\bigr)
    \]
    and a tuple \(\bar q\) from \(\namedset\) such that \(\alpha(\bar a_1,\bar q;b)\) and \(\beta(\bar q)\) hold.

    By \autoref{fact:induced-structure-after-enrichment}, \(\indstruc{\namedset}{\fulltheory}\) is distal. Apply \autoref{fact:code-extension} in \(\fulltheory\), with the distinguished set \(\namedset\), to obtain tuples \(\bar q_i\) from \(\namedset\) such that
    \[
        \bar a_i\bar q_i\equiv_b^{\fulltheory}\bar a_1\bar q
        \qquad(i\neq0),
    \]
    and \((\bar a_i\bar q_i)_{i\in\Q}\) is indiscernible with punctured sequence indiscernible over \(b\). Thus \(\alpha(\bar a_i,\bar q_i;b)\) and \(\beta(\bar q_i)\) hold for every \(i\neq0\). By indiscernibility, \(\beta(\bar q_0)\) holds as well.

    Apply \autoref{lem:cut-resolution} to \((\bar a_i\bar q_i)_{i\in\Q}\). Let \(\mathcal N_i\), with universes \(N_i\), be the resulting models, and let \(\bar n_i\) be their enumerations beginning with \(\bar a_i\bar q_i\). Thus \((\bar n_i)_{i\in\Q}\) is indiscernible, its puncture is indiscernible over \(b\), and \(b/N_i\) is resolved in \(\fulltheory\) for every \(i\neq0\). Fix \(s=-2\). Algebraic closure in the reduct is contained in algebraic closure in the expansion, so
    \[
        \operatorname{acl}_{\pairsupertheory}(N_s b)\cap\namedset\subseteq N_s.
    \]

    Choose \(\mathcal K\preccurlyeq\mathcal N_s\res\pairsuperlang\), with universe \(K\), of size at most \(\sizeof{\pairsupertheory}+\aleph_0\), containing \(\bar a_s\bar q_s\), and such that \(b/K\) is resolved in \(\pairsupertheory\). To obtain such a model, start with \(\mathcal K_0\preccurlyeq\mathcal N_s\res\pairsuperlang\) of this size bound containing \(\bar a_s\bar q_s\). Given \(\mathcal K_n\), with universe \(K_n\), take \(\mathcal K_{n+1}\preccurlyeq\mathcal N_s\res\pairsuperlang\) containing \(K_n\cup(\operatorname{acl}_{\pairsupertheory}(K_n b)\cap\namedset)\), of the same size bound. The preceding inclusion makes this possible inside \(N_s\). Put \(\mathcal K\coloneqq\bigcup_{n<\omega}\mathcal K_n\). The elementary chain theorem and finite character of algebraic closure give the required properties. Put \(p(y)\coloneqq\tp{b}{K}{\pairsupertheory}\). The hypothesis \(\resdist\) in \(\pairsupertheory\) applies to \(p\).

    Suppose first that \(p\) is co-distal over \(K\). Since \(K\subseteq N_s\), the sequence \((\bar a_i\bar q_i)_{-1<i<1}\) is indiscernible over \(K\), and its punctured sequence is indiscernible over \(Kb\). These properties remain true in the \(\pairsuperlang\)-reduct. By \autoref{def:distal}, the whole interval is indiscernible over \(Kb\) in this reduct. Hence \(\alpha(\bar a_0,\bar q_0;b)\) holds.

    Otherwise, \(p\) is generated by instances over \(K\) of weak semi-equations. Since \(\alpha(\bar a_s,\bar q_s;y)\in p\), compactness gives \(k<\omega\) and such instances \(\theta_\ell(\bar c_{\ell,s};y)\) (\(\ell<k\)), with \(\bar c_{\ell,s}\) from \(K\), whose conjunction implies \(\alpha(\bar a_s,\bar q_s;y)\). For each \(i\), let \(f_i:N_s\to N_i\) be the coordinate map given by the enumerations and put \(\bar c_{\ell,i}\coloneqq f_i(\bar c_{\ell,s})\). Punctured indiscernibility over \(b\) gives \(\theta_\ell(\bar c_{\ell,i};b)\) for every \(i\neq0\). Both indiscernibility properties remain true in \(\pairsupertheory\), so \autoref{def:weak-semi-equation} gives \(\theta_\ell(\bar c_{\ell,0};b)\) for every \(\ell<k\). Indiscernibility makes \(f_0\) elementary, so the implication from their conjunction to \(\alpha\) also holds after applying \(f_0\) to its parameters. Thus \(\alpha(\bar a_0,\bar q_0;b)\) holds in this case as well.

    Thus \(\alpha(\bar a_0,\bar q_0;b)\) and \(\beta(\bar q_0)\) both hold, so \(\varphi(\bar a_0;b)\) holds, contradicting the choice of the sequence.
\end{proof}

\subsection{Strong determination of NIP and distality}

Assume, as in \autoref{sec:specialized-tameness}, that \(\smallstruc\) is an \(\smalllang\)-structure with universe \(\smalldomain\), \(\namedsetlang\) is a relational language disjoint from \(\smalllang\), and \(\namedsetstruc\) is an \(\namedsetlang\)-structure whose universe is a subset of \(\smalldomain\). Let \(\fullstruc\coloneqq\smallstruc[\namedsetstruc]\).

Let \(\smalltheory\coloneqq\theory{\smallstruc}\), \(\fulltheory\coloneqq\theory{\fullstruc}\), and \(\namedsettheory\coloneqq\theory{\namedsetstruc}\). We work in a monster \(\fullmonster\succcurlyeq\fullstruc\) of \(\fulltheory\), and let \(\namedset\) denote its named set.

We get the following corollaries from \autoref{thm:enrichment-under-resolution}:

\begin{restatable}[Strong determination from pure stable embeddedness and resolution]{corollary}{findinganchors}\label{prop:finding-nip-anchors}\label{cor:distality-anchors}
    Assume \(\pse{\namedsettheory}\). Then
    \begin{itemize}
        \item If \(\resnip\) holds, then \(\namedsetstruc\) strongly determines NIP over \(\smallstruc\).
        \item If \(\resdist\) holds, then \(\namedsetstruc\) strongly determines distality over \(\smallstruc\).
    \end{itemize}
    In particular, if \(\resol{\smalltheory}\) holds, then \(\namedsetstruc\) strongly determines NIP over \(\smallstruc\) when \(\smalltheory\) is NIP, and strongly determines both NIP and distality when \(\smalltheory\) is distal.
\end{restatable}

\begin{proof}
    By \autoref{lem:pse}, \(\namedset\) is stably embedded in \(\fulltheory\), and every basic relation of \(\indstruc{\namedset}{\fulltheory}\) is definable in \(\namedsetstruc^{\fullmonster}\) over \(\namedset(\fullstruc)\). By elementarity, these definitions restrict to \(\namedsetstruc\).

    Fix \(\namedsetstruc'\) as in \autoref{def:strong-determination}. Name the parameters from \(\namedset(\fullstruc)\) used in these definitions by unary predicates for their singletons, and add the induced relations by definitions. Take a copy \(\namedsetstruc^*\) of the resulting structure in a language disjoint from the language of \(\fullstruc\). In \(\namedsetstruc'\) and in \(\smallstruc[\namedsetstruc']\), these steps amount to naming parameters and adding definitions, so they preserve and reflect NIP and distality by \autoref{fact:basic-tameness-preservation}.

    Take an elementary extension \(\struc\succcurlyeq \fullstruc[\namedsetstruc^*]\) whose \(\fulllang\)-reduct we may take as \(\fullmonster\). Let \(\mathcal R\) be the \(\operatorname{Lang}(\namedsetstruc^*)\)-structure on \(\namedset(\struc)\). By elementarity, \(\namedsetstruc^*\preccurlyeq\mathcal R\) and \(\mathcal R\) expands \(\indstruc{\namedset}{\fulltheory}\). Thus \(\fullstruc[\namedsetstruc^*]\) is a model of \(\fulltheory[\mathcal R]\). Apply \autoref{thm:enrichment-under-resolution} to \(\fulltheory\) and \(\mathcal R\). Removing the added names and definitions gives the two equivalences. The last item follows from the implications after \autoref{def:resolution-conditions} and the definition of strong determination.
\end{proof}

\begin{restatable}[Pure stable embeddedness and strong determination]{corollary}{pseandanchors}\label{cor:enrichment-reflects-tameness}
    Assume \(\pse{\namedsettheory}\). Then \(\namedsettheory\) is NIP and \(\namedsetstruc\) strongly determines NIP over \(\smallstruc\) if and only if \(\fulltheory\) is NIP, and analogously for distality.
\end{restatable}

\begin{proof}
    If \(\namedsettheory\) is NIP and \(\namedsetstruc\) strongly determines NIP over \(\smallstruc\), then \(\fulltheory\) is NIP by definition. Conversely, if \(\fulltheory\) is NIP, then, by \autoref{cor:specialized-nip-criterion}, \(\namedsettheory\) is NIP and the corresponding resolution condition holds. Thus \autoref{prop:finding-nip-anchors} gives strong determination.

    The same argument applies with distality instead of NIP.
\end{proof}

\section{Enrichments of the natural numbers and the real field}\label{sec:applications}

Using the machinery from the previous section, we prove some results around distal expansions of \((\N,<)\). We also generalize a result in \cite{hieronymi2017distal} about distal expansions of RCF.

\subsection{Tame expansions of \((\N,<)\)}\label{subsec:nat-anchor}

Recall \autoref{def:resolution-conditions} and \autoref{def:pse}. Also recall that, for a structure \(\struc\) and \(\namedset \subseteq \domain\), we denote as \(\indstruc{\namedset}{\struc}\) the structure with universe \(\namedset\) that has as relations the restrictions of all \(\emptyset\)-definable relations of \(\struc\) to \(\namedset\). Note that we do not require \(\namedset\) to be definable in \(\struc\). We start by proving the following theorem:

\begin{restatable}[Strong determination over the natural numbers]{theorem}{naturalnumberanchortheorem}\label{thm:natural-number-anchors}
    Let \(\natstruc\) be any distal expansion of \((\N,<)\) and let \(\natnamedset \subseteq \N\) be arbitrary. Then \begin{itemize}
        \item \(\natnamedset\) is stably embedded in \(\theory{\natstruc,\natnamedset}\);
        \item \(\indstruc{\natnamedset}{\natstruc}\) strongly determines NIP over \(\natstruc\);
        \item \(\indstruc{\natnamedset}{\natstruc}\) strongly determines distality over \(\natstruc\).
    \end{itemize}
    In particular, \(\theory{\natstruc,\natnamedset}\) is NIP if and only if \(\theory{\indstruc{\natnamedset}{\natstruc}}\) is, and analogously for distality.
\end{restatable}

If \(\natnamedset\) is finite, there is nothing to show. So suppose \(\natnamedset\) is infinite. We write \(\natnamedsetstruc \coloneqq \indstruc{\natnamedset}{\natstruc}\).

We aim to use \autoref{cor:distality-anchors}. Towards proving that its pure stable embeddedness and resolution assumptions hold in our setting, we first recall \autoref{def:homogenous-set} and \autoref{prop:homogeneous-sets-criterion}. In order to show that the latter can be applied, we need the following equivalent formulation of distality:

\begin{restatable}[Strong honest definition (SHD), Definition~1.7 in \cite{AschenbrennerChernikovGehretZiegler2022Distality}]{definition}{shddef}\label{def:shd}
    Let \(\struc\) be a structure and \(\varphi(\bar x;\bar y)\) a partitioned \(\lang{\struc}\)-formula. An \(\lang{\struc}\)-formula \(\theta(\bar x;\bar y_1,...,\bar y_k)\) with \(\sizeof{\bar y_i}=\sizeof{\bar y}\) (\(1 \leq i \leq k\)) is called a \emph{strong honest definition (SHD)} for \(\varphi(\bar x;\bar y)\) (in \(\struc\)) if, for every \(B \subseteq \domain^\sizeof{\bar y}\) with \(2 \leq \sizeof{B} < \aleph_0\) and \(\bar a \in \domain^\sizeof{\bar x}\), there are \(\bar b_1,...,\bar b_k \in B\) such that
    \begin{itemize}
        \item \(\bar a \in \theta(\struc; \bar b_1,...,\bar b_k)\);
        \item \(\theta(\struc;\bar b_1,...,\bar b_k)\) is \(B\)-homogeneous for \(\varphi(\bar x;\bar y)\).
    \end{itemize}
\end{restatable}

\begin{restatable}[Theorem~21 in \cite{ChernikovSimon2015ExternallyDefinableII}, Fact~1.8 in \cite{AschenbrennerChernikovGehretZiegler2022Distality}]{fact}{distalityviashds}\label{fact:distalty-via-shds}
    A theory is distal if and only if, for all its models \(\struc\), each partitioned formula has a strong honest definition in \(\struc\).
\end{restatable}

\begin{restatable}{lemma}{indstruchaspseandres}\label{lem:nat-ind-struc-has-pse-and-res}
    \(\resol{\theory{\natstruc}}\) and \(\pse{\theory{\natnamedsetstruc}}\) hold in \(\natstruc[\natnamedsetstruc]\).
\end{restatable}

\begin{proof}
    Let \(\varphi(\bar x;\bar y)\) be an \(\lang{\natstruc}\)-formula. Without loss assume \(\sizeof{\bar y}>0\). We show that there is an \(\lang{\natstruc}\)-formula \(\delta(\bar x;\bar z)\) such that every \(\bar a \in \N^\sizeof{\bar x}\) lies in the set defined by \(\delta(\bar x;\bar w)\) for some \(\bar w \in \natnamedset^\sizeof{\bar z}\) with that set \(\natnamedset^\sizeof{\bar y}\)-homogeneous for \(\varphi(\bar x;\bar y)\). This suffices to apply \autoref{prop:homogeneous-sets-criterion} and \autoref{cor:pse-from-homogeneous-sets}, yielding the lemma.
    
    By \autoref{fact:distalty-via-shds}, choose an SHD \(\theta(\bar x;\bar y_1,...,\bar y_k)\) for \(\varphi(\bar x;\bar y)\). For a tuple \(\bar v\), we denote as \(\bar v \leq z\) the formula asserting that no coordinate of \(\bar v\) is greater than \(z\), and we claim that \(\delta(\bar x; z,\bar y_1,...,\bar y_k) \coloneqq \bar x \leq z \land \theta(\bar x;\bar y_1,...,\bar y_k)\) is as sought.

    Indeed, let \(\bar a \in \N^\sizeof{\bar x}\). Choose \(w \in \natnamedset\) with \(w \geq \bar a\) and let \(\N_{\leq w}^\sizeof{\bar x} \coloneqq \{\bar a' \mid \bar a' \leq w\}\). For each \(\bar a' \in \N_{\leq w}^\sizeof{\bar x}\), if there is \(\bar w_{\bar a'} \in \natnamedset^\sizeof{\bar y}\) such that \(\varphi(\bar a';\bar w_{\bar a'}) \not \leftrightarrow \varphi(\bar a;\bar w_{\bar a'})\), choose one such \(\bar w_{\bar a'}\). Let \(B\) consist of these finitely many choices and add arbitrary elements from \(\natnamedset^\sizeof{\bar y}\) if necessary to ensure \(\sizeof{B} \geq 2\).

    By choice of \(\theta\), there are \(\bar b_1,...,\bar b_k \in B \subseteq \natnamedset^\sizeof{\bar y}\) such that \(\theta(\natstruc;\bar b_1,...,\bar b_k)\) contains \(\bar a\) and is \(B\)-homogeneous. We thus have \(\bar a \in \delta(\natstruc;w,\bar b_1,...,\bar b_k)\). It remains to show that \(\delta(\natstruc;w,\bar b_1,...,\bar b_k)\) is \(\natnamedset^\sizeof{\bar y}\)-homogeneous for \(\varphi(\bar x;\bar y)\).

    So assume \(\bar a' \in \delta(\natstruc;w,\bar b_1,...,\bar b_k)\) is such that there is \(\bar w_{\bar a'} \in \natnamedset^\sizeof{\bar y}\) with \(\varphi(\bar a';\bar w_{\bar a'}) \not \leftrightarrow \varphi(\bar a;\bar w_{\bar a'})\). Then \(\bar a' \in \N_{\leq w}^\sizeof{\bar x}\) so, by construction, there is \(\bar b \in B\) such that \(\varphi(\bar a';\bar b) \not \leftrightarrow \varphi(\bar a;\bar b)\). But this is impossible by \(\theta(\bar x;\bar y_1,...,\bar y_k)\) being an SHD for \(\varphi\). This concludes the proof.
\end{proof}

\begin{proof}[Proof of \autoref{thm:natural-number-anchors}]
    Because of \autoref{lem:nat-ind-struc-has-pse-and-res}, the theorem follows from \autoref{cor:distality-anchors} and \autoref{lem:pse}.
\end{proof}

The next proposition makes possible the following corollaries about the existence of distal expansions of \((\N,<)\).

\begin{restatable}[Thinning lemma, cf.\ Fact~6.2 and Lemma~6.5 in \cite{ConantDElbeeHaleviJimenezRideauKikuchi2025Enriching}]{proposition}{thinninglemma}\label{prop:thinning-lemma}
    Let \(\natstruc\) be an expansion of \((\N,<)\) with \(\lang{\natstruc}\) countable and let \(D \subseteq \N\) be infinite. Then there is an infinite \(S \subseteq D\) such that, for every \(\natnamedset \subseteq S\), \(\indstruc{\natnamedset}{\natstruc}\) is interdefinable with \((\natnamedset,<)\).
\end{restatable}

\begin{proof}
    Let \(\varphi_1(\bar x_1),\varphi_2(\bar x_2),...\) enumerate all \(\lang{\natstruc}\)-formulae in finitely many variables. By Ramsey, choose \(D_1 \subseteq D\) infinite such that the set of increasing \(\sizeof{\bar x_1}\)-tuples of \(D_1\) is homogeneous for \(\varphi_1(\natstruc)\), and let \(s_1 \coloneqq \min D_1\). Proceed by choosing \(D_2 \subseteq D_1 \setminus \{s_1\}\) infinite such that the set of increasing \(\sizeof{\bar x_2}\)-tuples of \(D_2\) is homogeneous for \(\varphi_2(\natstruc)\), and let \(s_2 \coloneqq \min D_2\). And so on. Set \(S \coloneqq \{s_1,s_2,...\}\).

    Now assume \(\natnamedset \subseteq S\). Then the truth value of every \(\lang{\natstruc}\)-formula is eventually constant on increasing tuples from \(\natnamedset\). We show by induction on \(\sizeof{\bar x}\) that, for every such formula \(\varphi(\bar x)\), \(\varphi(\natstruc) \cap \natnamedset^\sizeof{\bar x}\) is \(\emptyset\)-definable in \((\natnamedset,<)\).

    For \(\sizeof{\bar x} = 1\), \(\varphi(\natstruc) \cap \natnamedset\) is finite or cofinite, hence \(\emptyset\)-definable in \((\natnamedset,<)\).

    Suppose the claim holds for smaller arities and consider an \(\lang{\natstruc}\)-formula \(\varphi(\bar x)\) with \(\bar x = x_1,...,x_k\). There are finitely many quantifier-free \(\{=,<\}\)-types in \(k\) variables. Let \(p_j(\bar x)\) denote the \(j^{th}\) such type and write \(\varphi(\bar x)\) equivalently as \(\bigvee_j p_j(\bar x) \land \varphi(\bar x)\). It suffices to show that each \(p_j(\bar x) \land \varphi(\bar x)\) is \(\emptyset\)-definable in \((\natnamedset,<)\). There are two different cases, depending on \(p_j\). If \(p_j\) identifies variables, we invoke the induction hypothesis. If not, then, by permuting variables, it suffices to consider \(x_1<...<x_k \land \varphi(\bar x)\).

    Let \(V\) be a finite initial segment of \(\natnamedset\) such that the truth value of \(\varphi(\bar x)\) is constant on increasing tuples from \(\natnamedset \setminus V\). An increasing tuple that is not covered by \(\natnamedset \setminus V\) has its first coordinate in \(V\). Consider the finitely many instances \(\varphi(v,x_2,...,x_k)\) with \(v \in V\). Every point of \(\natnamedset\) is \(\emptyset\)-definable in both \(\natstruc\) and \((\natnamedset,<)\), so the induction hypothesis applies to every instance separately. From this, one easily assembles a definition of \(\varphi(\natstruc) \cap \natnamedset^\sizeof{\bar x}\) in \((\natnamedset,<)\).
\end{proof}

\begin{restatable}[Simultaneous distal expansion]{corollary}{simdistalexp}\label{cor:simultaneous-distal-expansions}
    Let \(\natstruc\) be a distal expansion of \((\N,<)\) with \(\lang{\natstruc}\) countable and let \(D \subseteq \N\) be infinite. Then there is an infinite \(S \subseteq D\) such that, for every family \((P_i)_{i \in I}\) of subsets of \(S\), \(\theory{\natstruc, (P_i)_{i \in I}}\) is distal.

    In particular, \(\mathcal N\) has \(2^{\aleph_0}\) pairwise non-interdefinable proper distal expansions by a unary predicate contained in \(D\).
\end{restatable}

\begin{proof}
    Choose \(S \subseteq D\) by \autoref{prop:thinning-lemma} and let \((P_i)_{i \in I}\) be a family of subsets of \(S\).

    Suppose first that \(I\) is finite. Let \(\natnamedset \coloneqq \bigcup_{i\in I} P_i\). If \(\natnamedset\) is finite, every new predicate was already \(\emptyset\)-definable, so there is nothing to show. If \(\natnamedset\) is infinite, we note that, by choice of \(S\), \((\natnamedset,<)\) is interdefinable with \(\indstruc{\natnamedset}{\natstruc}\). By \autoref{ex:examples-distal}, \((\natnamedset,<,(P_i)_{i\in I})\) is distal. Because \(\natnamedset\) is definable from \((P_i)_{i\in I}\), we get distality of \((\natstruc, (P_i)_{i\in I})\).

    Because both IP and non-distality can be witnessed in a finite sublanguage (see \autoref{lem:distal-witness}), we get the statement for infinite \(I\).

    For the last statement: since the language of \(\natstruc\) is countable, \(\natstruc\) defines only countably many subsets of \(\N\). Therefore, all but countably many such expansions are proper. Each proper expansion \((\natstruc,P)\), in turn, defines only countably many subsets of \(\N\), so each can only be interdefinable with countably many other such expansions. Therefore, we have \(2^{\aleph_0}\) pairwise non-interdefinable proper expansions.
\end{proof}

\begin{restatable}[An equivalent formulation of a question by Walsberg]{corollary}{walsbergequivalence}\label{cor:walsberg-equivalence}
    Let \(\natstruc\) be a distal expansion of \((\N,<)\) with \(\lang{\natstruc}\) countable. Then the following are equivalent:
    \begin{itemize}
        \item All NIP expansions of \((\N,<)\) are distal.
        \item All NIP expansions of \(\natstruc\) are distal.
    \end{itemize}
\end{restatable}

\begin{proof}
    The first statement immediately implies the second. Conversely, assume that all NIP expansions of \(\natstruc\) are distal and let \(\natstruc'\) be any NIP expansion of \((\N,<)\). We want to show that \(\natstruc'\) is distal.
    
    By \autoref{prop:thinning-lemma}, choose \(\natnamedset = \{r_0<r_1<...\} \subseteq \N\) such that \((\natnamedset,<)\) is interdefinable with \(\indstruc{\natnamedset}{\natstruc}\). By \autoref{thm:natural-number-anchors}, \((\natnamedset,<)\) strongly determines NIP and distality over \(\natstruc\). Now let \(\natnamedsetstruc\) be an expansion of \((\natnamedset,<)\) such that the map \(\N \to \natnamedset, n \mapsto r_n\) is an isomorphism between \(\natstruc'\) and \(\natnamedsetstruc\). We then have that \(\natstruc'\) is NIP if and only if \(\natnamedsetstruc\) is NIP if and only if \(\natstruc[\natnamedsetstruc]\) is NIP, and the same equivalences hold for distality. It follows that \(\natstruc'\) is distal.
\end{proof}

\subsection{Enrichments of the real field}

As another application of our abstract criteria, we show a strengthening of a result in \cite{hieronymi2017distal}.

\begin{restatable}[Strong determination over the real field]{theorem}{realfieldanchor}\label{thm:real-field-anchor}
    Let \(\realstruc\) be an o-minimal expansion of the ordered real field with field of exponents \(\Q\). Let \(\gamma>1\), \(\realnamedset\coloneqq\gamma^\Z\), and \(\realnamedsetstruc \coloneqq (\realnamedset,*,<)\). Then \(\realnamedsetstruc\) strongly determines NIP and distality over \(\realstruc\).
\end{restatable}

\begin{restatable}{observation}{realanchorisomorphictopresburger}\label{obs:real-anchor-isomorphic-to-presburger}
    \(\presstruc = (\Z,+,<) \cong \realnamedsetstruc\).
\end{restatable}

Again we aim to apply \autoref{thm:enrichment-under-resolution} through \autoref{prop:homogeneous-sets-criterion}. We first collect some results we use to verify the assumptions of the latter.

\begin{lemma}[Uniform stable embeddedness of standard Presburger arithmetic]\label{lem:standard-presburger-traces}
    The standard Presburger structure \(\presstruc\) is uniformly stably embedded in every elementary extension.
\end{lemma}

\begin{proof}
    Fix a Presburger formula \(\varphi(\bar x;\bar y)\). By \autoref{fact:presburger-qe}, it is a Boolean combination of integer-linear inequalities and congruences. Let \(\mathcal Z \succcurlyeq\presstruc\) and fix a parameter tuple \(\bar b\) from \(\mathcal Z\). After substituting \(\bar b\), each inequality has the form \(t(\bar x)<c\). If \(c\) is a standard integer, we can take it as a parameter. Otherwise \(c\) lies above or below all standard integers, so the inequality is constant on \(\Z^\sizeof{\bar x}\). Each congruence is determined by a standard residue. Since the Boolean combination is fixed, these choices give a finite list of defining formulae depending only on \(\varphi\).
\end{proof}

\begin{fact}[Consequences of Theorem~4.1.2 and Corollary~4.1.7 in \cite{Tychonievich2013Tameness}]\label{fact:cyclic-traces-and-witnesses}
    Let \(\realstruc\) be an o-minimal expansion of the ordered real field with field of exponents \(\Q\). Let \(\gamma>1\), and put \(\realnamedset\coloneqq\gamma^\Z\), \(H\coloneqq\gamma^{-\N}\), and \(\realnamedsetstruc \coloneqq (\realnamedset,*,<)\).
    \begin{enumerate}
        \item Every subset of \(\realnamedset^n\) definable in \((\realstruc,\realnamedset)\) with real parameters is definable in \(\realnamedsetstruc\) with parameters from \(\realnamedset\).
        \item For every \(X\subseteq\R^n\) definable in \((\realstruc,\realnamedset)\) with real parameters, there are \(k<\omega\) and a set \(Y\subseteq\R^{n+k}\) definable in \(\realstruc\), possibly with additional real parameters, such that for all \(\bar a\in\R^n\),
        \[
            \bar a\in X
            \quad\Longleftrightarrow\quad
            (\exists\bar h\in H^k)\,(\bar a,\bar h)\in Y.
        \]
    \end{enumerate}
\end{fact}

Indeed, \(H=\realnamedset\cap(0,1]\) and \(\realnamedset=H\cup H^{-1}\), so \((\realstruc,H)\) and \((\realstruc,\realnamedset)\) are interdefinable. For item~\(1\), partition \(\realnamedset^n\) according to which coordinates exceed \(1\), and invert those coordinates. The cited Theorem~4.1.2 gives a definition of each resulting subset of \(H^n\) in \((H,\cdot,<)\) over \(H\). Since \(H\) and inversion are definable in \(\realnamedsetstruc\), this gives the required definition on \(\realnamedset^n\). Item~\(2\) is the cited Corollary~4.1.7.

\begin{restatable}{lemma}{realanchordefinesindstruc}\label{lem:real-anchor-defines-indstruc}
    \(\realnamedsetstruc\) expands \(\indstruc{\realnamedset}{\realstruc}\).
\end{restatable}

\begin{proof}
    Every element of \(\realnamedset\) is \(\emptyset\)-definable in \(\realnamedsetstruc\), so \autoref{fact:cyclic-traces-and-witnesses}~(1) implies the lemma.
\end{proof}

Recall again \autoref{def:resolution-conditions} and \autoref{def:pse}. We are ready to show

\begin{restatable}{lemma}{realanchorhaspseandres}\label{lem:real-anchor-has-pse-and-res}
    Assume that in \(\realstruc\) every element of \(\R\) is named by a constant. Then \(\resol{\theory{\realstruc}}\) and \(\pse{\theory{\realnamedsetstruc}}\) hold in \(\realstruc[\realnamedsetstruc]\).
\end{restatable}

\begin{proof}
    By \autoref{lem:real-anchor-defines-indstruc}, we have \(\realnamedsetstruc \expands \indstruc{\realnamedset}{\realstruc}\).
    
    Let \(\varphi(\bar x;\bar y)\) be an \(\lang{\realstruc}\)-formula. We show that there are \(\lang{\realstruc}\)-formulae \(\delta_i(\bar x;\bar z_i)\) (\(1 \leq i \leq k\)) such that, for every \(\bar a \in \R^\sizeof{\bar x}\), there are \(i \in [1,k]\) and \(\bar g \in \realnamedset^\sizeof{\bar z_i}\) such that \(\bar a\) lies in the set defined by \(\delta_i(\bar x;\bar g)\) with that set \(\realnamedset^\sizeof{\bar y}\)-homogeneous for \(\varphi(\bar x;\bar y)\). We also have the definable well-order \(1,\gamma^{-1},\gamma,\gamma^{-2},\gamma^2,...\) on \(\realnamedset\). This suffices to apply \autoref{prop:homogeneous-sets-criterion} and \autoref{cor:pse-from-homogeneous-sets}, yielding the lemma.

    \(\realstruc\) is o-minimal, hence NIP. Furthermore, because of \autoref{obs:real-anchor-isomorphic-to-presburger} and \autoref{lem:standard-presburger-traces}, \(\realnamedsetstruc\) is uniformly stably embedded in its monster. Therefore, \autoref{lem:uniform-base-traces} applies and gives finitely many \(\lang{\realnamedsetstruc}\)-formulae \(\rho_i(\bar y;\bar z_i)\) (\(1 \leq i \leq k\)) with the following property: for all \(\bar a \in \R^\sizeof{\bar x}\), there are \(i \in [1,k]\) and \(\bar g \in \realnamedset^\sizeof{\bar z_i}\) such that \(\varphi(\bar a;\realstruc) \cap \realnamedset^\sizeof{\bar y} = \rho_i(\realnamedsetstruc; \bar g)\).

    Consider the relations
    \[
    C_i(\bar x;\bar z_i) \iff \bar z_i \in \realnamedset^\sizeof{\bar z_i} \land \forall \bar y \in \realnamedset^\sizeof{\bar y}: \varphi(\bar x;\bar y) \leftrightarrow \rho_i(\bar y;\bar z_i).
    \]
    By \autoref{fact:cyclic-traces-and-witnesses}~(2), there is \(\delta_i(\bar x;\bar z_i,\bar u_i)\) such that
    \[
    C_i(\bar x;\bar z_i) \iff \exists \bar h \in H^\sizeof{\bar u_i}: \delta_i(\bar x;\bar z_i,\bar h).
    \]
    Given \(\bar a \in \R^\sizeof{\bar x}\), we first find \(i \in [1,k]\) and \(\bar g \in \realnamedset^\sizeof{\bar z_i}\) such that \(\varphi(\bar a;\realstruc) \cap \realnamedset^\sizeof{\bar y} = \rho_i(\realnamedsetstruc;\bar g)\), and then we find \(\bar h \in H^\sizeof{\bar u_i}\) witnessing \(C_i(\bar a;\bar g)\). We have \(\bar a \in \delta_i(\realstruc;\bar g,\bar h) \subseteq C_i(\realstruc[\realnamedsetstruc];\bar g)\). For any \(\bar a' \in \delta_i(\realstruc;\bar g,\bar h)\) and \(\bar b \in \realnamedset^\sizeof{\bar y}\), it follows from the previous inclusion that \(\bar a' \in \varphi(\realstruc;\bar b) \iff \rho_i(\bar b;\bar g) \iff \bar a \in \varphi(\realstruc;\bar b)\) as required.
\end{proof}

\begin{proof}[Proof of \autoref{thm:real-field-anchor}]
    \(\realstruc\) is o-minimal, hence distal by \autoref{ex:examples-distal}. Therefore, \autoref{lem:real-anchor-has-pse-and-res} and \autoref{cor:distality-anchors} imply the theorem when \(\realstruc\) has a name for every real. Which is great since, by \autoref{fact:basic-tameness-preservation}, it suffices even when the latter is not true.
\end{proof}

Using another fact, we can also prove a sharpness result for \autoref{thm:real-field-anchor}.

\begin{fact}[Theorem~1.3 in \cite{Hieronymi2010ClosedDiscrete}]\label{fact:two-cyclic-subgroups}
    Let \(\alpha,\beta\in\R_{>0}\) with \(\alpha\neq1\) and \(\log_\alpha(\beta)\notin\Q\). Then the expansion \((\rcfstruc,\alpha^\Z,\beta^\Z)\) of the ordered real field by predicates for the two subgroups defines \(\Z\).
\end{fact}

\begin{restatable}[Sharpness of \autoref{thm:real-field-anchor}]{corollary}{sharpnessofrealanchor}\label{cor:sharpness-of-real-anchor}
    Let \(\realstruc\) be an o-minimal expansion of the ordered real field. Let \(\gamma>1\), \(\realnamedset\coloneqq\gamma^\Z\), and \(\realnamedsetstruc \coloneqq (\realnamedset,*,<)\). Then the following are equivalent:
    \begin{itemize}
        \item \(\realstruc\) has field of exponents \(\Q\).
        \item \(\realnamedsetstruc\) strongly determines NIP over \(\realstruc\).
        \item \(\realnamedsetstruc\) strongly determines distality over \(\realstruc\).
    \end{itemize}
\end{restatable}

\begin{proof}
    \autoref{thm:real-field-anchor} gives the implications from the first item to the other two. If the first item is false, choose \(r \in \R\) positive and irrational such that \(x \mapsto x^r\) is definable in \(\realstruc\). Then \((\realstruc,\realnamedset)\) defines \((\gamma^r)^\Z\). Since \(\log_\gamma \gamma^r\) is irrational, we get from \autoref{fact:two-cyclic-subgroups} that \((\realstruc,\realnamedset)\) defines \(\Z\). But \((\Z,*)\) has IP, so \(\realstruc[\realnamedsetstruc]\) has IP. By \autoref{obs:real-anchor-isomorphic-to-presburger} and \autoref{ex:examples-distal}, \(\realnamedsetstruc\) is distal. Thus, the second and third statements fail.
\end{proof}

\begin{restatable}{corollary}{realfieldpresburgerexpansions}\label{cor:real-field-presburger-expansions}
    Let \(\realstruc\) be an o-minimal expansion of the ordered real field with field of exponents \(\Q\). Let \(\gamma>1\), \(\realnamedset\coloneqq\gamma^\Z\), and \(\realnamedsetstruc \coloneqq (\realnamedset,*,<)\). Suppose \(\mathcal Z\) is an expansion of the standard model \(\presstruc\) of Presburger arithmetic and write \(\gamma^{\mathcal Z}\) for the unique expansion of \(\realnamedsetstruc\) making \(\Z \to \realnamedset, z \mapsto \gamma^z\) an isomorphism between \(\mathcal Z\) and \(\gamma^{\mathcal Z}\).

    Then \(\realstruc[\gamma^{\mathcal Z}]\) is NIP if and only if \(\mathcal Z\) is, and analogously for distality.
\end{restatable}

\section{Tame expansions of Presburger arithmetic}\label{sec:presburger-extensions}

In the previous section, we proved the existence of certain expansions of \(\natpresstruc\). In particular, we proved that there is an infinite subset \(\natnamedset\) of \(\N\) such that, for every \(S\subseteq \natnamedset\), the Presburger-induced structure on \(S\) is interdefinable with \((S,<)\). Moreover, we will further reduce Walsberg's question to expansions of Presburger arithmetic by a single unary predicate.

Throughout, we call a set \(\natnamedset=\{r_0<r_1<...\}\subseteq \N\) a \emph{sequence}. We define \(\suc{}:\natnamedset\to \natnamedset,r_n\mapsto r_{n+1}\) and \(\suc{-1}:\natnamedset\to \natnamedset,r_0\mapsto r_{0},r_{n+1}\mapsto r_n\). We say that a property of elements of \(\natnamedset\) holds \emph{always} if it holds for all \(r \in \natnamedset\) and we say that it holds \emph{eventually} if it holds on some tail of \(\natnamedset\).

For any set \(\natnamedset \subseteq \N\), we write \(I(\natnamedset) \coloneqq \indstruc{\natnamedset}{\natpresstruc}\).

\subsection{Sequences with minimal Presburger-induced structure}\label{subsec:min-presburger-anchor}

Consider a sequence \(\natnamedset=\{r_0<r_1<...\}\subseteq\N\). We call \((\frac{r_{n+1}}{r_n})_{n<\omega}\) its \emph{sequence of successor ratios}, omitting the first ratio if \(r_0=0\). If it converges to some \(\lambda \in [1,\infty]\), we write \(\frac{r_{n+1}}{r_n}\to \lambda\) and call \(\lambda\) the \emph{sr-limit of \(\natnamedset\)}.

We characterize exactly those sequences \(\natnamedset\), for which \(I(\natnamedset)\) is interdefinable with \((\natnamedset,<)\), and those sequences all of whose subsets have this property as well.

\begin{restatable}{theorem}{minimalindstruc}\label{thm:minimal-induced-structure}
    Suppose \(\natnamedset = \{r_0<r_1<...\} \subseteq \N\). Then the following are equivalent:
    \begin{itemize}
        \item \(I(\natnamedset)\) is interdefinable with \((\natnamedset,<)\).
        \item \(\natnamedset\) has an sr-limit that is either infinite or transcendental, and, for all \(m \geq 1\), \(r_n \mod m\) is eventually constant.
    \end{itemize}
\end{restatable}

We need a bit of preparation for the proof. The following two lemmas are direct consequences of \autoref{fact:presburger-qe}.

\begin{restatable}{lemma}{definindstruc}\label{lem:sufficient-for-interdef-with-indstruc}
    Let \(\natnamedsetstruc\) be a structure with universe \(\natnamedset \subseteq \N\). Then \(\natnamedsetstruc \expands I(\natnamedset)\) if and only if the following relations are definable in \(\natnamedsetstruc\):
    \[
    a_1x_1+...+a_kx_k<h \qquad (a_i,h\in\Z),
    \]
    and
    \[
    x\equiv u\pmod m \qquad (m\geq1,\ 0\leq u<m).
    \]
\end{restatable}

\begin{restatable}[Rounding lemma]{lemma}{roundinglemma}\label{lem:rounding}
    Let \(\natnamedset \subseteq \N\) be nonempty, put \(r_0\coloneqq\min \natnamedset\), and let
    \[
    L(\bar x)=c+\sum_{i=1}^k a_ix_i
    \]
    be an integer affine expression. Define
    \[
    F_L(\bar x)=
    \begin{cases}
    \max\{r\in \natnamedset:r\leq \sizeof{L(\bar x)}\},&
    \natnamedset\cap[0,\sizeof{L(\bar x)}]\neq\varnothing,\\
    r_0,&\text{otherwise}.
    \end{cases}
    \]
    Then \(F_L:\natnamedset^k\to \natnamedset\) is \(I(\natnamedset)\)-definable.
\end{restatable}

We also need a few results about definability in orders of type \(\omega\).

\begin{fact}[Exercise~3.4.4 in \cite{marker:model-theory}]\label{fact:natural-order-qe}
    Let \(\suc{}\colon\N\to\N\) be given by \(\suc{}(n)=n+1\). The theory of \((\N,0,<,\suc{})\) eliminates quantifiers.
\end{fact}

\begin{restatable}{lemma}{definablefuncsinorder}\label{lem:defnable-funcs-in-order}
    Let \(\natnamedset\) be a sequence and \(\natnamedsetstruc\) an expansion of \((\natnamedset,<,\suc{},\suc{-1},r_0)\) by an arbitrary number of unary predicates. Suppose that \(D \subseteq \natnamedset\) and \(f:D\to \natnamedset\) is quantifier-free definable in \(\natnamedsetstruc\). Then there is a quantifier-free definable finite partition of \(D\) such that, on each part, \(f\) is a constant or \(f=\suc{\pm j}\) for some \(j<\omega\).
\end{restatable}

\begin{proof}
    Without loss, we assume \(\natnamedset=\N\). Let \(\psi(x;y)\) define \(f\). First, we choose \(H\) such that, for all \(n>H\), every term built from \(n\) occurring in \(\psi\) is of the form \(n+d\) for some integer \(d\). We then choose \(K\) greater than \(2\sizeof{d}\) for all of these \(d\).

    We then partition \(\{m \in f(D) \mid m>H\}\) by the sequences of truth values of all atoms in \(\psi\) involving \(y\) but not \(x\). There are finitely many such classes and we choose \(M>H\) greater than all members of all finite classes. From each infinite class, we take two representatives bigger than \(M\) and then choose \(N\) large enough so that \(N-K\) is greater than all of these representatives.

    Now suppose that \(f(n)=m\) with \(n>N\) and \(m>M\). Then \(m\) belongs to one of the infinite classes.

    If \(m<n-K\), then, replacing \(m\) by one of the representatives of its class, all atoms involving only \(m\) keep the same truth value and so do atoms comparing terms in \(n\) with terms in \(m\). Atoms in only \(n\) keep their truth value vacuously. But then \(\psi\) would not define a function, which is absurd. If \(m>n+K\), then we replace \(m\) by a greater member of its infinite class, and the same argument gives a contradiction again.

    Therefore, either \(m\leq M\) or \(\sizeof{m-n}\leq K\). We make \(M\) bigger, if needed, to cover all \(f(n)\) for \(n\leq N\) in \(D\). Then each \(f(n)\) is one of
    \[
    0,...,M, \quad \suc{j}(n), \quad \suc{-j}(n) \quad 0 \leq j \leq K.
    \]
    From the quantifier-free formulae \(\psi(x;t(x))\), where \(t\) is one of the previous terms, we get our partition.
\end{proof}

\begin{restatable}{lemma}{definabilityinorder}\label{lem:definability-in-order}
    Let \(\natnamedset = \{r_0<r_1<...\} \subseteq \N\). Then the subsets of \(\natnamedset\) definable in \((\natnamedset,<)\) are exactly the finite and cofinite sets, and the definable functions \(\natnamedset \to \natnamedset\) are exactly the ones that are eventually constant or eventually equal to \(\suc{j}\) for some \(j \in \Z\).
\end{restatable}

\begin{proof}
    By \autoref{fact:natural-order-qe}, we have quantifier elimination after adding the first element and successor. Then the first claim is immediate and the second follows from \autoref{lem:defnable-funcs-in-order} by noticing that from the finite partition exactly one class is infinite.
\end{proof}

Another lemma is about divisibility.

\begin{restatable}{lemma}{divisibility}\label{lem:divisibility}
    Suppose \(r_n\in\N\) (\(n<\omega\)) satisfy, for all \(n\geq N\), some recurrence \(a_0r_n+a_1r_{n+1}+...+a_dr_{n+d}=0\) with \(a_0,...,a_d\in \Z\) and \(a_0 \neq 0\). Assume there is a prime \(p\) not dividing \(a_0\) such that, for all \(k\geq 1\), we eventually have \(p^k \mid r_n\). Then \(r_n=0\) for all \(n \geq N\).
\end{restatable}

\begin{proof}
    By the recurrence, we propagate the divisibility by \(p^k\) back to \(N\) for every \(k\). Then \(r_N=0\) and everything after is \(0\) by the same argument.
\end{proof}

We now prove the two directions in \autoref{thm:minimal-induced-structure} separately.

\begin{restatable}{lemma}{minimalindstrucd1}\label{lem:minimal-induced-structure-d1}
    Suppose \(\natnamedset = \{r_0<r_1<...\} \subseteq \N\) and \(I(\natnamedset)\) is interdefinable with \((\natnamedset,<)\). Then \(\natnamedset\) has an sr-limit that is either infinite or transcendental, and, for all \(m \geq 1\), \(r_n \mod m\) is eventually constant.
\end{restatable}

\begin{proof}
    First, every residue class is Presburger definable, so definable in \(I(\natnamedset)\). By \autoref{lem:definability-in-order}, they are finite or cofinite, and, for each modulus, exactly one is cofinite. Hence the residues are eventually constant.

    Next, for every positive rational \(\frac{a}{b}\) with \(b>0\), the set \(\{r_n \mid br_{n+1}<ar_n\}\) is \(I(\natnamedset)\)-definable, hence \(\frac{r_{n+1}}{r_n}<\frac{a}{b}\) is either eventually true or eventually false. Therefore, \(\natnamedset\) has an sr-limit \(\lambda\).

    Now assume \(\lambda = 1\) and define \(F(r_n) \coloneqq \max\{r \in \natnamedset \mid r \leq 2r_n\}\). By \autoref{lem:rounding}, this is definable and, because of \(F(r_n)\geq r_n\), unbounded, so, by \autoref{lem:definability-in-order}, eventually \(F = \suc{j}\) for some \(j \in \Z\). Therefore, \(2r_n < r_{n+j+1}\). But, by assumption, \(\frac{r_{n+j+1}}{r_n}\to 1^{j+1}=1\), which is absurd. So \(\lambda \in (1,\infty]\).

    Finally, suppose \(\lambda\) is a zero of \(P(X) = \sum_{i \leq d}a_iX^i \in \Z[X]\) with \(a_0 \neq 0\). Let \(e_n \coloneqq P(\suc{})(r_n) = \sum_{0\leq i \leq d}a_ir_{n+i}\). Again, we look at \(F = r_n \mapsto \max(\{r \in \natnamedset \mid r \leq \sizeof{e_n}\} \cup \{r_0\})\), which is definable by \autoref{lem:rounding}. \(F\) cannot eventually be \(\suc{j}\) for \(j \in \Z\), because \(\frac{r_{n+j}}{r_n}\to \lambda^j >0\), while \(\frac{\sizeof{e_n}}{r_n}\to P(\lambda)= 0\). By \autoref{lem:definability-in-order}, \(F\) is eventually constant, say equal to \(r_j\). Then, eventually, \(\sizeof{e_n}<r_{j+1}\). Thus \(e_n\) takes only finitely many values eventually. Each set \(\{r_n \mid e_n = c\}\) is definable in \(I(\natnamedset)\), hence finite or cofinite. By what we have proved, one must be cofinite, so \(e_n\) is eventually constant.

    Let \(u_n \coloneqq r_{n+1}-r_n>0\). Then, eventually,
    \[
    0=e_{n+1}-e_n = a_0(r_{n+1}-r_n)+...+a_d(r_{n+d+1}-r_{n+d})=a_0u_n+...+a_du_{n+d}.
    \]
    Now take a prime \(p\) not dividing \(a_0\). For every \(k\geq1\), eventual constancy of \(r_n\bmod p^k\) gives \(p^k\mid u_n\) eventually. Then \autoref{lem:divisibility} gives \(u_n=0\) eventually. Hence, \(r_n\) is constant eventually, contradicting \(\lambda \neq 1\).
\end{proof}

\begin{restatable}{lemma}{transcendentallimitsign}\label{lem:transcendental-limit-sign}
    Suppose \(\natnamedset = \{r_0<r_1<...\} \subseteq \N\) has an sr-limit \(\lambda\) that is either transcendental or infinite, and let \(a_1,...,a_t \in \Z\) be nonzero. Then there are \(\epsilon>0\) and \(D \in \N\) such that both of the following hold:
    \begin{itemize}
        \item For large enough \(n_t\) and \(n_1<...<n_t\) arbitrary,
        \[
        \sizeof{\sum_{1\leq i\leq t}a_ir_{n_i}}\geq \epsilon r_{n_t}.
        \]
        \item For every \(h \in \Z\), \(n_t\) large enough and \(n_1<...<n_t\), the sign of \(\sum_{1\leq i\leq t}a_ir_{n_i}-h\) depends only on the list \((\min(n_t-n_i,D+1))_{1\leq i <t}\).
    \end{itemize}
\end{restatable}

\begin{proof}
    Assume \(\lambda = \infty\). Then
    \[
    \sizeof{\sum_{1\leq i<t}a_ir_{n_i}} \leq \sum_{1\leq i<t}\sizeof{a_i}r_{n_i} = o(r_{n_t}).
    \]
    Thus the sign is that of \(a_t\) and we also have a lower bound for the first item.

    Now suppose \(\lambda\) is transcendental. We then always have \(\frac{r_{n+d}}{r_n}\to \lambda^d\). Let \(1<q<\lambda\). We can find \(C\) such that, for \(m\leq n\) and \(n\) large enough, \(\frac{r_m}{r_n} \leq Cq^{m-n}\). Indeed, if \(m\) is also large, we get this immediately, and then we just choose \(C\) large enough to account for the finitely many \(m\) that are not large enough.

    Now suppose the first item is false. Then we have \((n_{1,\ell},...,n_{t,\ell})_{\ell<\omega}\) with \(n_{t,\ell}\to \infty\) such that
    \[
    \frac{\sum_{1\leq i \leq t}a_ir_{n_{i,\ell}}}{r_{n_{t,\ell}}} = \sum_{1\leq i \leq t}a_i\frac{r_{n_{i,\ell}}}{r_{n_{t,\ell}}} \to 0.
    \]
    We take a subsequence of these tuples such that each \(n_{t,\ell}-n_{i,\ell}\) is either constant, say \(d_i\), or goes to \(\infty\), in which case we put \(d_i=\infty\). In the previous sum, a constant distance \(d_i\) gives the limit \(a_i\lambda^{-d_i}\) and an infinite distance gives eventually \(0 \leq \frac{r_{n_{i,\ell}}}{{r_{n_{t,\ell}}}} \leq Cq^{-(n_{t,\ell}-n_{i,\ell})}\to 0\), so the corresponding summand tends to \(0\). Therefore, that sum goes to \(\sum_{i:d_i<\infty} a_i\lambda^{-d_i}\) which is not \(0\) since \(\lambda\) is transcendental. Thus, the first item holds, and we get \(\epsilon\) as required.

    For the second item, suppose first that \(h=0\) and that no \(D\) works. Then, for every \(\ell<\omega\), we find \(n_{1,\ell}<...<n_{t,\ell}\) and \(m_{1,\ell}<...<m_{t,\ell}\) with \(n_{t,\ell},m_{t,\ell}>\ell\) such that, for all \(1\leq i<t\),
    \[
    \min(n_{t,\ell}-n_{i,\ell},\ell+1)=\min(m_{t,\ell}-m_{i,\ell},\ell+1),
    \]
    but the sums \(\sum_{1\leq i\leq t}a_ir_{n_{i,\ell}}\) and \(\sum_{1\leq i\leq t}a_ir_{m_{i,\ell}}\) have different signs.

    As above, we take a subsequence such that each \(n_{t,\ell}-n_{i,\ell}\) is constant or goes to \(\infty\) and let \(d_i\) be its limit. By the previous equality, \(m_{t,\ell}-m_{i,\ell}\) has the same limit. Thus, dividing the two sums by \(r_{n_{t,\ell}}\) and \(r_{m_{t,\ell}}\), respectively, we get the same nonzero limit \(\sum_{i:d_i<\infty}a_i\lambda^{-d_i}\), a contradiction.

    Now let \(h\in\Z\). By the first item, for \(n_t\) large enough, subtracting \(h\) does not change the sign of the sum. So the same \(D\) works.
\end{proof}

\begin{restatable}[cf.\ Lemma~5.6.4 in \cite{Lambotte2021TamePairs}]{lemma}{minimalindstrucd2}\label{lem:minimal-induced-structure-d2}
    Suppose \(\natnamedset = \{r_0<r_1<...\} \subseteq \N\) such that \(\natnamedset\) has an sr-limit that is either infinite or transcendental, and, for all \(m \geq 1\), \(r_n \mod m\) is eventually constant. Then \(I(\natnamedset)\) is interdefinable with \((\natnamedset,<)\).
\end{restatable}

\begin{proof}
    By \autoref{lem:sufficient-for-interdef-with-indstruc}, it suffices to show that linear inequalities and congruence colors are definable in \((\natnamedset,<)\). The latter is immediate by \autoref{lem:definability-in-order}. For the former, consider \(\varphi(\bar x)\coloneqq a_1x_1+...+a_kx_k<h\). There are finitely many quantifier-free \(\{=,<\}\)-types in \(k\) variables. Let \(p_j(\bar x)\) denote the \(j^{th}\) such type and write \(\varphi(\bar x)\) equivalently as \(\bigvee_j p_j(\bar x) \land \varphi(\bar x)\). It suffices to show that each \(p_j(\bar x) \land \varphi(\bar x)\) is \(\emptyset\)-definable in \((\natnamedset,<)\). If \(p_j\) identifies variables, we combine their coefficients and remove the terms if the coefficients sum to \(0\). After permuting variables, it suffices to consider \(x_1<...<x_k \land a_1x_1+...+a_kx_k-h<0\).

    Now, by the second item of \autoref{lem:transcendental-limit-sign}, the sign of the inequality is eventually determined by one of finitely many difference vectors. A tuple of sequence elements having one particular difference vector is definable because \(n_k-n_i=d \iff \suc{d}(x_i)=x_k\) for \(0\leq d\leq D\), and \(n_k-n_i>D \iff \suc{D}(x_i)<x_k\). The finite initial segment on which this does not hold can be covered by individual definitions.
\end{proof}

This concludes the proof of \autoref{thm:minimal-induced-structure}. We can also ask for the class of sequences that hereditarily have a minimal Presburger-induced structure.

\begin{restatable}{corollary}{herminimalindstruc}\label{thm:hereditarily-minimal-induced-structure}
    Suppose \(\natnamedset = \{r_0<r_1<...\} \subseteq \N\). Then the following are equivalent:
    \begin{itemize}
        \item For all \(S \subseteq \natnamedset\), \(I(S)\) is interdefinable with \((S,<)\).
        \item \(\natnamedset\) has an sr-limit that is infinite, and, for all \(m \geq 1\), \(r_n \mod m\) is eventually constant.
    \end{itemize}
\end{restatable}

\begin{proof}
    Suppose the first item holds. By \autoref{thm:minimal-induced-structure}, the residue colors stop alternating and \(\natnamedset\) has an sr-limit \(\lambda\). If \(\lambda\) were finite, consider \(S=\{r_{3n},r_{3n+1} \mid n<\omega\}\). This has two subsequences of successor ratios, one converging to \(\lambda\) and the other to \(\lambda^2\). But then \(S\) would not have an sr-limit and \autoref{thm:minimal-induced-structure} gives a contradiction.

    Conversely, suppose the second point holds. The claim is immediate for finite \(S\). For infinite \(S\), both properties are preserved under taking subsequences, so the first point follows by \autoref{thm:minimal-induced-structure}.
\end{proof}

\begin{restatable}{example}{exherminimalindstruc}\label{ex:hereditarily-minimal-induced-structure}
    For every integer \(K \geq 2\), \(\{(n+K)! \mid n<\omega\}\) has an sr-limit that is infinite, and, for all \(m \geq 1\), \((n+K)! \mod m\) is eventually constant.
\end{restatable}

\subsection{An equivalence between a question by Tong and a question by Walsberg}

We first observe that, if there is an NIP, non-distal expansion of \(\natpresstruc\) in any language, then, by \autoref{lem:distal-witness} and \autoref{fact:basic-tameness-preservation}, there is such an expansion by a single relation. Our strategy will now be to encode this relation into one unary predicate preserving and reflecting NIP and distality between the corresponding expansions of \(\natpresstruc\).

\begin{restatable}[cf.\ Theorem~7.16 in \cite{ConantDElbeeHaleviJimenezRideauKikuchi2025Enriching}]{theorem}{reductiontounary}\label{thm:reduction-to-unary}
    Suppose \(\struc\) is a distal expansion of \(\natpresstruc\) in a countable language. Then, for any expansion \(\natstruc\) of \((\N,<)\) with finite signature, there is \(P \subseteq \N\) such that \(\indstruc{P}{\struc}\) is bi-interpretable with \(\natstruc\). In particular,
    \begin{itemize}
        \item \((\struc,P)\) is NIP if and only if \(\natstruc\) is NIP;
        \item \((\struc,P)\) is distal if and only if \(\natstruc\) is distal.
    \end{itemize}
\end{restatable}

\begin{restatable}[Coding maps]{lemma}{injectivitylemma}\label{lem:injectivity-of-coding}
    Suppose \(\natnamedset = \{r_0<r_1<...\} \subseteq \N_{>0}\), \(C\in\N\) with \(C \geq 2\) and, always, \(r_{n+1}>Cr_n\). Then the following hold:
    \begin{itemize}
        \item For integers \(e_0,...,e_m\) with \(\sizeof{e_i} < C\) and \(e_m \neq 0\), the sign of \(\sum_{i\leq m}e_ir_i\) is the sign of \(e_m\).
        \item For every \(h \geq 1\) with \(2^h \leq C\), the map \(\zeta_h:\N^h \to \N, x_1...x_h \mapsto \sum_{1 \leq i \leq h}2^{i-1}x_i\) is injective on \(\natnamedset^h\).
    \end{itemize}
\end{restatable}

\begin{proof}
    First, we have that \(r_i \leq C^{i-m}r_m\) for all \((i \leq m)\). Thus
    \[
    \sizeof{\sum_{i<m}e_ir_i}\leq (C-1)r_m\sum_{1 \leq j\leq m}C^{-j}=(1-C^{-m})r_m<r_m \leq \sizeof{e_m}r_m.
    \]
    The sum of the first \(m\) terms can therefore not change the sign of \(e_mr_m\).

    For the second item, suppose \(\bar x,\bar y \in \natnamedset^h\) are such that \(\zeta_h(\bar x)=\zeta_h(\bar y)\). For all \(n < \omega\), we define
    \[
    e_n \coloneqq \sum_{i : x_i = r_n} 2^{i-1} - \sum_{i : y_i = r_n} 2^{i-1}.
    \]
    Then \(e_n \neq 0\) for finitely many \(n\) and we have
    \[
    \sum_{n<\omega}e_nr_n=0.
    \]
    Both sums in the definition of \(e_n\) lie in \([0,2^h)\). Thus, \(\sizeof{e_n} < 2^h\leq C\). If any \(e_n\) was nonzero, then, by the first point,
    \[
    \sum_{n<\omega}e_nr_n\neq0,
    \]
    which is contradictory. So all of the \(e_n\) are \(0\). But then \(\bar x=\bar y\) as desired.
\end{proof}

\begin{proof}[Proof of \autoref{thm:reduction-to-unary}]
    We may assume that \(\natstruc\) is relational. We first let \(h\) be bigger than all arities of relations in \(\natstruc\). By \autoref{prop:thinning-lemma} and throwing away elements if necessary, we choose \(\natnamedset=\{r_0<r_1<...\}\subseteq\N_{>0}\) such that \(\indstruc{\natnamedset}{\struc}\) is interdefinable with \((\natnamedset,<)\) and \(r_{n+1}>2^h r_n\) for all \(n<\omega\). We let \(\natnamedsetstruc\) be an expansion of \((\natnamedset,<)\) such that \(\natnamedsetstruc \cong \natstruc\).

    Let \(W_1,...,W_k\) be the relations of \(\natnamedsetstruc\) of positive arity and let \(h_j\) be the arity of \(W_j\). The coding maps \(\zeta_{h_j}\) in \autoref{lem:injectivity-of-coding} are \(\emptyset\)-definable in \(\struc\) and injective on the respective powers of \(\natnamedset\). Define \(m\coloneqq k+1\) and
    \[
    P\coloneqq\{mr\mid r\in R\}\cup \bigcup_{1\leq j\leq k} \{m\zeta_{h_j}(\bar r)+j\mid\bar r\in W_j\}.
    \]

    In \(\indstruc{P}{\struc}\), we interpret \(\natnamedsetstruc\) on \(m\natnamedset=P\cap m\N\) via \(r\mapsto mr\). Indeed, for \(\bar r\in\natnamedset^{h_j}\), we have
    \[
    W_j(\bar r) \iff (\exists p\in P)\,p=\zeta_{h_j}(m\bar r)+j,
    \]
    since \(\zeta_{h_j}(m\bar r)=m\zeta_{h_j}(\bar r)\). Both divisibility by \(m\) and the equation on the right are Presburger definable.

    Conversely, in \(\natnamedsetstruc\), we take the disjoint union of \(\natnamedset\) and the \(W_j\), using the \(\emptyset\)-definable elements \(r_0,...,r_k\) to distinguish the summands. We identify this union with \(P\) via the maps
    \[
    r\mapsto mr,\qquad \bar r\mapsto m\zeta_{h_j}(\bar r)+j \quad (1\leq j\leq k).
    \]
    To see that this gives an interpretation of \(\indstruc{P}{\struc}\), take a \(\lang{\struc}\)-formula \(\varphi(\bar x)\) and fix for each variable the summand it comes from. Composing \(\varphi\) with the corresponding maps gives, on the resulting power of \(\natnamedset\), a relation \(\emptyset\)-definable in \((\natnamedset,<)\) by choice of \(\natnamedset\). The further restrictions to the \(W_j\) are definable in \(\natnamedsetstruc\).

    The two compositions are definably isomorphic to the original structures. On \(\natnamedset\), we take the inclusion into the first summand. On the copy of \(P\), we take the identity on \(m\natnamedset\) and the maps \(\bar x\mapsto\zeta_{h_j}(\bar x)+j\) on the other summands. Thus \(\indstruc{P}{\struc}\) and \(\natnamedsetstruc\) are bi-interpretable. The two equivalences now follow from \autoref{thm:natural-number-anchors} and \autoref{fact:basic-tameness-preservation}.
\end{proof}

\begin{restatable}{corollary}{walsbertong}\label{cor:walsberg-tong-equivalence}
    Suppose \(\natstruc\) is a distal expansion of \(\natpresstruc\) and \(\mathcal Z\) a distal expansion of \(\presstruc\), both in countable languages. Then the following are equivalent:
    \begin{itemize}
        \item All NIP expansions of \((\N,<)\) are distal.
        \item For all \(\natnamedset \subseteq \N\), if \((\natstruc,\natnamedset)\) is NIP, it is distal.
        \item For all \(\natnamedset \subseteq \N\), if \((\mathcal Z,\natnamedset)\) is NIP, it is distal.
    \end{itemize}
\end{restatable}

\begin{proof}
    The first item clearly implies the second. Conversely, if the first item fails, then, by \autoref{lem:distal-witness}, there is an NIP, non-distal expansion of \((\N,<)\) in a finite language. By \autoref{thm:reduction-to-unary}, the second item fails as well.

    For the last item, let \(\mathcal A\coloneqq \indstruc{\N}{\mathcal Z}\). Since there is an \(\emptyset\)-definable bijection between \(\Z\) and \(\N\) in \(\Z_{\mathrm{Pr}}\), we have that \(\mathcal Z\) and \(\Z_{\mathrm{Pr}}[\mathcal A]\) are interdefinable. Thus, by \autoref{lem:bi-interpetability}, for every \(R\subseteq\N\), the structures \((\mathcal Z,R)\) and \((\mathcal A,R)\) are bi-interpretable. Since \(\mathcal A\) is distal by \autoref{fact:basic-tameness-preservation}, the last item follows from the equivalence of the first two.
\end{proof}

\appendix
\section{Extending indiscernible sequences}\label{app:extending-indiscernibles}\label{app:extending-sequences}

\subsection{Alternating insertion}\label{app:alternating-insertion}

We use the setting of \autoref{sec:abstract-criteria}, in particular the notation
\(\tau(2i)=4i\) and \(\tau(2i+1)=4i+3\), and the notion of indiscernibility w.r.t.\ order and parity from
\autoref{subsec:nip-criterion}.

\alternatinginsertion*

\begin{proof}
    We first construct an indiscernible sequence with tuples from
    \(\namedset\) attached to every entry. We then arrange indiscernibility
    over \(\bar b\) with respect to order and parity and restore the even entries.

    By \autoref{fact:indiscernible-extraction}, choose a \(\bar b\)-indiscernible
    sequence realizing the EM-type over \(\bar b\) of
    \[
        (\bar a_{2i},\bar q_{2i},\bar a_{2i+1})_{i<\omega}.
    \]
    Index the resulting sequence by countably many successive intervals,
    each consisting of one first block followed by countably many further
    blocks. In interval \(k\), write these blocks as
    \[
        (\bar h_k,\bar r_k,\bar t_k),\qquad
        (\bar e_{k,0},\bar s_{k,0},\bar o_{k,0}),\qquad
        (\bar e_{k,1},\bar s_{k,1},\bar o_{k,1}),\quad\ldots.
    \]
    Every block in interval \(k\) precedes every block in interval \(k+1\). \(e\) stands for even and \(o\) for odd.
    The tuples \(\bar r_k\) and \(\bar s_{k,n}\) are from \(\namedset\).

    The projection to the first two coordinates has the original
    \(\bar b\)-indiscernible EM-type of
    \((\bar a_{2i}\bar q_{2i})_{i<\omega}\). The projection to the first and
    third coordinates likewise has the  EM-type of
    \((\bar a_{2i}\bar a_{2i+1})_{i<\omega}\) over \(\bar b\).
    Reading the first and third coordinates of each block in order gives an
    indiscernible sequence: any finite increasing tuple obtained this way
    has the type of an increasing tuple from the original
    \((\bar a_i)_{i<\omega}\).

    Put
    \[
        H=\bigcup_{k<\omega}\operatorname{ran}(\bar h_k),
        \quad
        R=\bigcup_{k<\omega}\operatorname{ran}(\bar r_k),
        \quad
        \bar E_n=(\bar e_{k,n})_{k<\omega},
        \quad
        \bar O_n=(\bar o_{k,n})_{k<\omega}.
    \]
    The sequence
    \[
        \bar E_0,\bar O_0,\bar E_1,\bar O_1,\ldots
    \]
    is indiscernible over \(H\). Indiscernibility of the full triples over \(\bar b\) also gives
    \[
        \bar E_n\equiv_{\bar bHR}\bar E_m,
        \qquad
        \bar O_n\equiv_{\bar bHR}\bar O_m
        \qquad(n,m<\omega).
    \]

    It follows that
    \[
        \bar E_0\equiv_{HR}\bar O_0.
    \]
    Otherwise, a formula over \(HR\) distinguishing them would distinguish \(\bar E_n\) from \(\bar O_n\) in the same way for every \(n\). It would therefore alternate infinitely often on \(\bar E_0,\bar O_0,\bar E_1,\bar O_1,\ldots\). This contradicts \autoref{lem:dependent-trace-no-alternation}, since \(R \subseteq \namedset\).

    Choose an automorphism \(\sigma\) fixing \(HR\) and sending
    \(\bar E_0\) to \(\bar O_0\). The sequence
    \[
        \bar h_0\bar r_0,\quad
        \bar e_{0,0}\bar s_{0,0},\quad
        \bar h_1\bar r_1,\quad
        \bar e_{1,0}\bar s_{1,0},\quad\ldots
    \]
    is an increasing subsequence of the projection to the first two
    coordinates of the blocks, so it is indiscernible. Its image under
    \(\sigma\) is the indiscernible sequence \((\bar d_i)_{i<\omega}\)
    defined by
    \[
        \bar d_{2k}=\bar h_k\bar r_k,
        \qquad
        \bar d_{2k+1}=\bar o_{k,0}\sigma(\bar s_{k,0}).
    \]

    Write \(\bar c_i\) for the initial \(\bar a\)-coordinates of
    \(\bar d_i\). Although \(\sigma\) need not fix \(\bar b\), these
    initial coordinates are the previously chosen entries
    \[
        \bar h_0,\bar o_{0,0},\bar h_1,\bar o_{1,0},\ldots.
    \]
    They come from distinct increasing blocks, alternately taking the first
    and third coordinates. Indiscernibility over \(\bar b\) therefore
    gives
    \begin{equation}\label{eq:insertion-intermediate-types}
        (\bar c_i)_{i<\omega}\equiv_{\bar b}
            (\bar a_{\tau(i)})_{i<\omega},
        \qquad
        (\bar d_{2i})_{i<\omega}\equiv_{\bar b}
            (\bar a_{2i}\bar q_{2i})_{i<\omega}.
    \end{equation}
    In particular, \((\bar c_i)_{i<\omega}\) is indiscernible over
    \(\bar b\) with respect to order and parity.
    
    By \autoref{fact:indiscernible-extraction}, choose a \(\bar b\)-indiscernible
    sequence of pairs realizing the EM-type over \(\bar b\) of
    \((\bar d_{2i},\bar d_{2i+1})_{i<\omega}\), and write
    \((\bar f_i)_{i<\omega}\) for the resulting entries read in order. This sequence is still indiscernible.
    Its projection to the initial coordinates has the same full type over
    \(\bar b\) as \((\bar c_i)_{i<\omega}\), because the pairs of those
    coordinates were already indiscernible over \(\bar b\).
    Similarly, \((\bar f_{2i})_{i<\omega}\) retains the type over
    \(\bar b\) of the corresponding even entries in
    \eqref{eq:insertion-intermediate-types}.

    Consider \((\bar f_{\tau(i)})_{i<\omega}\). Each selected entry comes
    from a distinct pair, so this sequence is indiscernible over
    \(\bar b\) with respect to order and parity, as well as indiscernible.
    Its projection has kept the required type over \(\bar b\), since
    \(\tau\) preserves parity and that projection already depended only
    on order and parity. Its even entries form a subsequence of
    \((\bar f_{2i})_{i<\omega}\), so their type over \(\bar b\) is still
    that of \((\bar a_{2i}\bar q_{2i})_{i<\omega}\).
    Via an automorphism over \(\bar b\) we send all these even entries to the
    original entries. Applying that automorphism to the whole sequence and
    writing the resulting entries as \(\bar a'_i\bar q_i\), one checks that they satisfy both conditions stated in the lemma.
\end{proof}

\subsection{Extending a sequence at a cut to models}\label{app:cut-enlargement}

A \emph{Dedekind cut} \(c=(J^-,J^+)\) in a linear order \(J\) is a partition \(J=J^-+J^+\) into nonempty sets such that \(J^-\) has no last element and \(J^+\) has no first element. A tuple \emph{fills} this cut in an indiscernible sequence \(I=(\bar u_t)_{t\in J}\) if inserting it between the two sides leaves the sequence indiscernible.

Suppose that \(\fulltheory\) is NIP. For a parameter set \(A\), let \(\lim^-_I(c/A)\) consist of the formulae over \(A\) which hold of \(\bar u_t\) for all \(t\in J^-\) sufficiently close to the cut from the left. By \autoref{lem:dependent-trace-no-alternation}, every formula or its negation eventually holds there. Any finitely many formulae in \(\lim^-_I(c/A)\) hold together sufficiently close to the cut, so this is a complete consistent type.

We use the following two results.

\begin{fact}[Proposition~1.10 and Lemma~2.8 in \cite{Simon2013Distal}]\label{fact:shrinking-and-base-change}\label{fact:cut-shrinking-base-change}
    Let \(I=(\bar u_t)_{t\in J}\) be indiscernible in an NIP theory \(\fulltheory\).
    \begin{enumerate}
        \item For every finite tuple \(\bar b\) and every formula \(\varphi(\bar x_1,\ldots,\bar x_n;\bar b)\), there is a finite convex partition of \(J\) such that \[ \varphi(\bar u_{t_1},\ldots,\bar u_{t_n};\bar b)\quad\Longleftrightarrow\quad\varphi(\bar u_{s_1},\ldots,\bar u_{s_n};\bar b) \] whenever \(t_1<\cdots<t_n\) and \(s_1<\cdots<s_n\) all lie in one part.
        \item Let \(A\) contain all coordinates of all entries of \(I\), and let \((c_\alpha)_{\alpha<\kappa}\) be pairwise distinct Dedekind cuts in \(J\). If \(\bar v_\alpha\) fills \(c_\alpha\) in \(I\) for every \(\alpha<\kappa\), then there are tuples \((\bar v'_\alpha)_{\alpha<\kappa}\) such that \[ (\bar v'_\alpha)_{\alpha<\kappa}\equiv_I(\bar v_\alpha)_{\alpha<\kappa},\qquad \bar v'_\alpha\models\lim^-_I(c_\alpha/A)\quad(\alpha<\kappa). \]
    \end{enumerate}
\end{fact}

As a consequence of the first point, we get:

\begin{lemma}\label{lem:partition}
    Let \(I=(\bar u_t)_{t\in J}\) be indiscernible in an NIP theory \(\fulltheory\) and let \(\bar b\) be a finite tuple. Then \(J\) has a partition into at most \(2^{\sizeof{\fulltheory}+\sizeof{\bar u_t}+\aleph_0}\) convex sets on each of which the sequence is indiscernible over \(\bar b\).
\end{lemma}

\begin{proof}
    Let \(\mu=\sizeof{\fulltheory}+\sizeof{\bar u_t}+\aleph_0\). A formula involving finitely many sequence entries uses only finitely many coordinates. Projecting every entry onto the union of those coordinate positions lets us apply the first item of \autoref{fact:cut-shrinking-base-change}. There are at most \(\mu\) choices of a formula and the coordinates it uses. Consider the common refinement of the resulting finite convex partitions: two indices belong to the same refined part exactly when they belong to the same part of every original partition. Each refined part is convex, and the sequence on it is indiscernible over \(\bar b\), since every formula has the same truth value on any two increasing tuples of the appropriate length from that part. A refined part is determined by specifying one part of each finite partition, so there are at most \(\aleph_0^\mu=2^\mu\) refined parts.
\end{proof}

\cutmodelenlargement*

\begin{proof}
    Put \(J_0=\Q\setminus\{0\}\) and \(\mu=\sizeof{\fulltheory}+\sizeof{\bar a_0}+\aleph_0\). Choose \(\kappa>2^\mu\), and let \(J=\kappa\times J_0\) have the lexicographic order, so that it consists of \(\kappa\) successive copies of \(J_0\). Write \(c_\alpha\) for the cut at the omitted zero in copy \(\alpha\). By \autoref{fact:indiscernible-extraction}, take a \(\bar b\)-indiscernible sequence \(I=(\bar u_{\alpha,i})_{(\alpha,i)\in J}\) with the same EM-type over \(\bar b\) as the original punctured sequence. We will extend its entries to model enumerations and then choose one copy on which the required indiscernibility over the parameter tuple holds.

    For each \(\alpha<\kappa\), choose a tuple \(\bar v_\alpha\) which fills \(c_\alpha\) in the whole sequence \(I\) and satisfies \begin{equation}\label{eq:cut-enlargement-copies} ((\bar u_{\alpha,i})_{i\in J_0},\bar v_\alpha)\equiv_{\bar b}((\bar a_i)_{i\in J_0},\bar a_0). \end{equation} To justify this choice, consider finitely many indices from \(J\). Map the selected indices in copy \(\alpha\) to their original rational indices. Map those in earlier copies below all these indices and below zero, and those in later copies above all these indices and above zero, preserving order. The selected entries of \(I\) have the same type over \(\bar b\) as the corresponding original entries. Transporting \(\bar a_0\) along this identification supplies a witness to the finite requirements, both for the displayed type and for filling the cut. Compactness gives \(\bar v_\alpha\). By item~2 of \autoref{fact:shrinking-and-base-change}, it is fine to choose these tuples separately.

    Choose an elementary submodel containing one entry of \(I\), of size at most \(\mu\), and enumerate it by a tuple beginning with that entry. Copy this enumeration over every other entry by automorphisms, and apply \autoref{fact:indiscernible-extraction} over \(\emptyset\) to the sequence of enumerations. Its projection to the original coordinates still has the type of \(I\), because that projected sequence was already indiscernible. An automorphism therefore sends the projected sequence back to \(I\). We obtain an indiscernible sequence \(W=(\bar w_t)_{t\in J}\), where every \(\bar w_t\) begins with \(\bar u_t\) and has the type of the original model enumeration. In particular, each \(\bar w_t\) enumerates an elementary submodel, and all these tuples have the same length, at most \(\mu\). Let \(A\) be the set of all coordinates of all entries of \(W\).

    Apply item~2 of \autoref{fact:shrinking-and-base-change} to \(I\), the family \((\bar v_\alpha)_{\alpha<\kappa}\), and \(A\). It gives tuples \(\bar v'_\alpha\models\lim^-_I(c_\alpha/A)\) whose joint type over \(I\) is that of \((\bar v_\alpha)_{\alpha<\kappa}\). Hence there is one automorphism \(\sigma\) fixing every entry of \(I\) and sending every \(\bar v_\alpha\) to \(\bar v'_\alpha\). Put \(\bar b'=\sigma(\bar b)\). Applying \(\sigma\) to \eqref{eq:cut-enlargement-copies} gives, for every \(\alpha<\kappa\), \begin{equation}\label{eq:cut-enlargement-moved-parameter} ((\bar u_{\alpha,i})_{i\in J_0},\bar v'_\alpha,\bar b')\equiv((\bar a_i)_{i\in J_0},\bar a_0,\bar b). \end{equation} The preservation of the joint type is what gives the same tuple \(\bar b'\) for every copy. We keep the previously constructed sequence \(W\); the tuples \(\bar v'_\alpha\) already have the required limit types over its coordinate set \(A\).

    We apply \autoref{lem:partition} to \(W\) and \(\bar b'\). Since \(\sizeof{\bar w_t}\leq\mu\), we obtain a partition of \(J\) into at most \(2^\mu\) convex parts on each of which \(W\) is indiscernible over \(\bar b'\). For every copy not contained in one part, choose two distinct parts \(P<Q\) which it meets. No two copies can give the same pair: a point of \(Q\) in the earlier copy would precede a point of \(P\) in the later copy, contradicting \(P<Q\). Thus at most \((2^\mu)^2=2^\mu\) copies are split. Since \(\kappa>2^\mu\), choose a copy \(\alpha\) contained in one part. The sequence \((\bar w_{\alpha,i})_{i\in J_0}\) is therefore indiscernible over \(\bar b'\).

    It remains to choose a model enumeration at the missing index, beginning with \(\bar v'_\alpha\). Consider the complete type \[ p(\bar z)=\lim^-_W(c_\alpha/A). \] Every \(\bar w_t\) begins with \(\bar u_t\), so a formula over \(A\) on the initial coordinates holds eventually along \(W\) to the left of the cut exactly when it holds eventually along \(I\). Thus the projection of \(p\) to those coordinates is \(\lim^-_I(c_\alpha/A)\), which is realized by \(\bar v'_\alpha\). Take a realization \(\bar w^\circ\) of \(p\), with initial tuple \(\bar u^\circ\). Since \(\bar u^\circ\equiv_A\bar v'_\alpha\), an automorphism over \(A\) sends \(\bar u^\circ\) to \(\bar v'_\alpha\). Its image \(\bar w_*\) of \(\bar w^\circ\) still realizes \(p\) and begins with \(\bar v'_\alpha\). Moreover, \(p\) extends the common type over \(\emptyset\) of the entries of \(W\). Hence \(\bar w_*\) is an automorphic image of an entry of \(W\), so it enumerates an elementary submodel and has length at most \(\mu\).

    The tuple \(\bar w_*\) fills \(c_\alpha\) in \(W\). Indeed, fix finitely many old entries and a formula involving them and the proposed inserted entry. All the coordinates of the old entries belong to \(A\). For \(t\) sufficiently close to the cut from the left, \(\bar w_t\) lies after all selected entries on the left and before all selected entries on the right. Indiscernibility of \(W\) gives the required truth value on this increasing tuple. Since \(\bar w_*\) realizes the left limit type over \(A\), substituting \(\bar w_*\) for \(\bar w_t\) gives the same truth value. Thus inserting \(\bar w_*\) preserves indiscernibility.

    Keep the \(\alpha^{th}\) copy and insert \(\bar w_*\) at zero. The resulting sequence of model enumerations is indiscernible, and its punctured sequence is indiscernible over \(\bar b'\) by the choice of \(\alpha\). By \eqref{eq:cut-enlargement-moved-parameter}, its initial coordinates together with \(\bar b'\) have the type of \((\bar a_i)_{i\in\Q}\) together with \(\bar b\). An automorphism sends these initial coordinates and \(\bar b'\) to the given sequence and \(\bar b\). Its images of the model enumerations are the required tuples \(\bar m_i\), all of the same length at most \(\mu\).
\end{proof}

\bibliographystyle{plainnat}
\bibliography{references}

\end{document}